\documentclass{article}
\usepackage{amsmath,amssymb,amsthm,enumitem,mathtools,color}
\usepackage{url,authblk}
\usepackage{geometry}
\IfFileExists{dsfont.sty}{\usepackage{dsfont}}{\let\mathds\mathbf}
\newcommand{\N}{\mathbb{N}}
\newcommand{\Z}{\mathbb{Z}}
\newcommand{\R}{\mathbb{R}}
\newcommand{\Q}{\mathbb{Q}}
\newcommand{\T}{\mathbb{T}}
\newcommand{\E}{\mathbb{E}}
\newcommand{\eps}{\varepsilon}
\newcommand{\floor}[1]{\lfloor #1\rfloor}
\newcommand{\norm}[1]{\lVert #1\rVert}
\newcommand{\nnorm}[1]{\lvert\!|\!| #1|\!|\!\rvert}

\DeclareMathOperator{\sgn}{sgn}
\usepackage{mathtools}

\makeatletter
\newtheorem*{rep@theorem}{\rep@title}
\newcommand{\newreptheorem}[2]{
	\newenvironment{rep#1}[1]{
		\def\rep@title{#2 \ref{##1}}
		\begin{rep@theorem}}
		{\end{rep@theorem}}}
\makeatother
\newreptheorem{theorem}{Theorem}

\DeclarePairedDelimiter{\seminorm}{\lvert\!\lvert\!\lvert}{\rvert\!\rvert\!\rvert}
\newtheorem{introtheorem}{Theorem}
\newtheorem{introcorollary}[introtheorem]{Corollary}
\newtheorem{theorem}{Theorem}[section]
\newtheorem{proposition}[theorem]{Proposition}
\newtheorem{corollary}[theorem]{Corollary}
\newtheorem{lemma}[theorem]{Lemma}

\newtheorem{problem}[theorem]{Problem}
\theoremstyle{definition}
\newtheorem{definition}[theorem]{Definition}
\newtheorem{remark}[theorem]{Remark}
\newtheorem{example}[theorem]{Example}
\title{Equidistribution and multiple convergence along $n\sin n$}
\author[1]{Andrew Best}
\affil[1]{{\small Beijing Institute of Mathematical Sciences and Applications}}
\author[2]{Andreu Ferr\'e Moragues}
\affil[2]{{\small Department of Mathematical Analysis and Applied Mathematics, Faculty of Mathematics, Complutense University of Madrid, 28040 Madrid, Spain}
}

\date{\today}

\begin{document}
	\maketitle
	
	\begin{abstract}
		We prove equidistribution of the sequence $a_n \coloneq \floor{n\sin n}$ on nilmanifolds and use this to establish convergence of multiple ergodic averages along $a_n,2a_n,\dotsc,ra_n$. In particular, we show, using a new polynomialization argument via the theory of continued fractions, that these averages have the same $L^2(\mu)$ limit as the Szemer\'{e}di averages along $n,2n,\dotsc,rn$. This solves a problem of Frantzikinakis. A natural extension to iterates of the form $\floor{n\sin(\omega n)}$ is established (when $\omega/\pi \notin \Q$) by refining the method to deal with the case where $\omega/\pi$ does not have finite irrationality exponent. 
	\end{abstract}
    
	\section{Introduction}\label{sec:introduction}
	
	In his seminal paper \cite{Furstenberg}, Furstenberg initiated the study of multiple ergodic averages. It was Host--Kra (and also Ziegler independently, cf. \cite{Ziegler}) who obtained the first complete answer in \cite{HK} to the following question posed by Furstenberg in \cite{Furstenberg}. Let $(X,\mathcal B,\mu,T)$ be a probability measure-preserving system, and let $f_1,\dots,f_r \in L^{\infty}(\mu)$. Does the limit
	\[
	\lim_{N \to \infty} \frac 1N \sum_{n=1}^N T^nf_1T^{2n}f_2\dots T^{rn}f_r
	\]
	exist in $L^2(\mu)$, where, as usual, $Tf = f \circ T$? Following ideas of Furstenberg and Katznelson in \cite{FK}, Conze and Lesigne in \cite{CL} studied the special case of three powers of $T$ under the additional assumption of total ergodicity. Later, to answer the question fully, Host and Kra further developed and used the theory of factors and nilmanifolds in \cite{HK}, showing an affirmative answer to Furstenberg's question.
	
	Polynomial iterates have also played a central role in the development
	of the theory of multiple ergodic averages; see, for example, the survey \cite{ertau}.
	The first key result, shown by Bergelson in \cite{BergWMPET}, was that, when $T$ is weakly mixing,
	\[
	\lim_{N\to\infty}\frac1N\sum_{n=1}^N
	T^{p_1(n)}f_1\cdots T^{p_r(n)}f_r
	=
	\prod_{j=1}^r\int_X f_j\,{\rm d}\mu
	\]
	in $L^2(\mu)$, provided that $p_1,\dots,p_r$ are nonconstant
	integer-valued polynomials whose pairwise differences are nonconstant.
	The proof introduced PET induction, which combines a suitable induction
	on polynomial families with the van der Corput trick.
	Norm convergence of polynomial multiple
	ergodic averages for arbitrary invertible probability-preserving
	systems was obtained through the work of Host and Kra
	\cite{HKpoly} and Leibman \cite{LeibmanPoly}.
	
	These methods also led to results for nonpolynomial iterates.
	Bergelson and H{\aa}land Knutson extended the weakly mixing polynomial
	ergodic theorem to suitable families of tempered functions
	\cite{berghaaland} using a  polynomialization idea that would be further developed by
	Frantzikinakis and Wierdl in \cite{frawierdl09}. The latter two established, in their Theorem~A',
	multiple recurrence along $\floor{a(n)}$ when $a$ belongs to a Hardy
	field and
	\[
	\frac{a(t)}{t^k}\longrightarrow\infty,
	\qquad
	\frac{a(t)}{t^{k+1}}\longrightarrow0,
	\]
	for some nonnegative integer $k$.
	A key ingredient of their argument is the construction, by Taylor
	expansion, of polynomial patterns in the range of $\floor{a(n)}$.
	The existence of a derivative tending to zero at infinity makes it possible to control the approximation error. This is a way to apply polynomial ergodic methods to sequences that are not polynomial. See further developments in, e.g., 
	\cite{DKS23}, \cite{DonosoKoutsogiannisKucaSunTsinas},  \cite{DonosoKoutsogiannisKucaSunTsinas2},
	\cite{FrantzikinakisKuca},
	\cite{KoutsogiannisVariable},
	\cite{KoutsogiannisTempered}, \cite{FrantzikinakisHardy},
	\cite{TsinasHardy}.
	
	Frantzikinakis asked in \cite[Problem~28]{Fopen} whether the sequence
	$a(n)\coloneq\floor{n\sin n}$ has the following two properties.
	First, for every invertible probability-preserving system
	$(X,\mathcal B,\mu,T)$, every $r\in\N$, and all
	$f_1,\dots,f_r\in L^\infty(\mu)$, do the averages
	\[
	\frac1N\sum_{n=1}^N
	T^{a(n)}f_1\cdots T^{ra(n)}f_r
	\]
	converge in $L^2(\mu)$?
	Second, for every such system, every $r\in\N$, and every
	$A\in\mathcal B$ with $\mu(A)>0$, is there an $n\in\N$ with
	$a(n)\ne0$ such that
	\[
	\mu\bigl(A\cap T^{-a(n)}A\cap\cdots\cap T^{-ra(n)}A\bigr)>0?
	\]
	We answer these questions by proving the stronger assertion,
	also proposed in \cite{Fopen}, that the oscillatory averages have
	the same $L^2(\mu)$ limit as the corresponding averages with
	$a(n)$ replaced by $n$. This is the content of the first of two main theorems:
	\begin{introtheorem}\label{thm:convergence}
		Let $(X,\mathcal B,\mu,T)$ be an invertible
		probability-preserving system, $k_1,\dotsc,k_r$ be distinct nonzero integers, and $f_1,\ldots,f_r\in L^\infty(\mu)$. Then
		\begin{equation*}
			\lim_{N\to\infty}
			\left\|\frac1N\sum_{n=1}^N\prod_{j=1}^r T^{k_j \floor{n \sin n}}f_j
			-\frac1N\sum_{n=1}^N\prod_{j=1}^r T^{k_j n}f_j\right\|_{L^2(\mu)}
			\ =\ 0\,.
		\end{equation*}
		In particular, the oscillatory averages converge in $L^2(\mu)$.
	\end{introtheorem}
	
	For undefined terms in the discussion below, one may consult Section~\ref{sec:background}. Theorem~\ref{thm:convergence} is obtained by combining a Host--Kra seminorm estimate (see Proposition~\ref{prop:characteristic}) and a suitable equidistribution result on nilmanifolds (see Theorem~\ref{thm:equidistribution}). This approach had been used before in, e.g., the work of Frantzikinakis and Wierdl \cite{frawierdl09}, and Frantzikinakis later showed in \cite{fra23jointergodicity} that it could be further exploited to better explain the phenomenon of joint ergodicity. 
	
	To be more precise, Frantzikinakis showed in \cite[Theorem~1.10(ii)]{fra23jointergodicity} that one has joint ergodicity on ergodic nilsystems for the sequences
	$\floor{p_1(n)\sin n},\dots,\floor{p_r(n)\sin n}$ when
	$1,p_1,\dots,p_r\in\Z[n]$ are linearly independent, i.e., writing $\mu$ for the Haar measure on a given nilmanifold $X$, for all $f_1,\ldots, f_r \in L^\infty(\mu)$, 
	\[
	\lim_{N \to \infty} \frac{1}{N}\sum_{n=1}^N f_1(T^{\floor{p_1(n)\sin n}}x)\cdots f_r(T^{\floor{p_r(n)\sin n}}x) = \prod_{j=1}^r \int_X f_j \ {\rm d}\mu 
	\]
	in $L^2(\mu)$. However, both the seminorm estimates and the full equidistribution for arbitrary step nilmanifolds needed to treat arbitrary measure-preserving systems were unavailable.
	The standard strategy combining the van der Corput trick and Taylor approximation would require $x \mapsto x \sin x$ to have a higher-order derivative that tends to $0$ as $x \to \infty$, which does not hold.

	In this paper, we overcome this difficulty with a different polynomialization method. Namely, using a suitable sequence of continued fraction convergents of $1/(2\pi)$ enables a Taylor approximation argument to work on $n \sin n$. Some of these ideas also appear in \cite{daskalakis}, where pointwise convergence along oscillatory iterates of $T$ for a single function is studied.
	
	Our proof needs only that the irrationality exponent of $\pi$ is finite (see Definition~\ref{def:irrexp}). In \cite{ZZ}, it was shown that the irrationality exponent of $\pi$ is less than $8$. However, in order to streamline our proof, we have used the recent result from OpenAI that shows that the irrationality exponent of $\pi$ is, in fact, equal to $2$ (cf. \cite{oaipi}).
	
	The necessary equidistribution result for nilmanifolds is the following theorem.
	\begin{introtheorem}\label{thm:equidistribution}
		Let $X=G/\Gamma$ be a finite step nilmanifold, $g\in G$, and $x\in X$. Then, for every $F\in C(X)$,
		\begin{equation*}
			\lim_{N\to\infty}\frac1N\sum_{n=1}^N F(g^{\floor{n \sin n}}x) \ = \ \lim_{N\to\infty}\frac1N\sum_{n=1}^N F(g^n x)\,.
		\end{equation*}
		Equivalently, $(g^{\floor{n \sin n}}x)_{n\in \N}$ is equidistributed in $\overline{\{g^n x:n\in\Z\}}$ with respect to the Haar measure.
	\end{introtheorem}

	It is natural to wonder whether one has results analogous to Theorems~\ref{thm:convergence}~and~\ref{thm:equidistribution} for sequences of the form $\floor{n\sin(\omega n)}$, as long as $\omega/\pi \notin \Q$. The answer is yes. 
	\begin{introtheorem}\label{thm:omega}
		Let $\omega\in\R$ satisfy $\omega/\pi\notin\Q$.
		Then the conclusions of Theorems~\ref{thm:convergence}
		and~\ref{thm:equidistribution} remain valid with
		$\floor{n\sin n}$ replaced throughout by
		$\floor{n\sin(\omega n)}$.
	\end{introtheorem}
	To extend the proofs of Theorems~\ref{thm:convergence}~and~\ref{thm:equidistribution} to the case where $\omega/\pi$ has infinite irrationality exponent, an additional argument is needed; see Section~\ref{sec:omega}.
	
	One important consequence of Theorem~\ref{thm:convergence} is the following oscillatory version of the dynamical version of Szemer\'edi's theorem.
	\begin{introcorollary}\label{cor:recurrence}
		Let $(X,\mathcal B,\mu,T)$ be an invertible probability-preserving
		system, let $A\in\mathcal B$ with $\mu(A)>0$, and let $r\in\N$.
		Then
		\[
		\begin{aligned}
			&\lim_{N\to\infty}\frac 1N \sum_{n=1}^N
			\mu\bigl(A\cap T^{-\floor{n\sin n}}A\cap\cdots\cap T^{-r\floor{n\sin n}}A\bigr)=\\
			&\lim_{N\to\infty}\frac 1N\sum_{n=1}^N
			\mu\bigl(A\cap T^{-n}A\cap\cdots\cap T^{-rn}A\bigr)>0.
		\end{aligned}
		\]
	\end{introcorollary}
	Recall that for $E\subset\Z$, its \textbf{upper Banach density} is defined by
	\[
	d^*(E)\coloneq\limsup_{N\to\infty}\sup_{M\in\Z}\frac{|E\cap\{M+1,\ldots,M+N\}|}{N}.
	\]
	Combining the previous corollary with the Furstenberg correspondence principle (cf. \cite{Furstenberg})
	then gives the following combinatorial consequence.
	
	\begin{introcorollary}\label{cor: combinatorial consequences}
		Let $E \subset  \Z$ be a set with $d^*(E)>0$. Then, for every $r \in \N$, the set
		\[
		\{ n \in \N : d^*(E \cap (E-\floor{n\sin n}) \cap \dots \cap (E-r\floor{n \sin n}))>0\}
		\]
		has positive lower density.
	\end{introcorollary}
	By Theorem~\ref{thm:omega}, both corollaries remain valid with
	$\floor{n\sin n}$ replaced by $\floor{n\sin(\omega n)}$
	whenever $\omega/\pi\notin\Q$.
	
	The structure of the paper is as follows. Section~\ref{sec:background} provides the necessary background in ergodic theory, seminorms, and nilmanifolds. Section~\ref{sec:approximation}
	shows how to polynomialize sine. Section~\ref{sec:proof of Thm 2} uses this, along with some standard tools, to prove Theorem~\ref{thm:equidistribution}. Section~\ref{sec:convergence} establishes the seminorm estimate Proposition~\ref{prop:characteristic}, which, together with Theorem~\ref{thm:equidistribution}, allows us to prove Theorem~\ref{thm:convergence}; Corollaries~\ref{cor:recurrence} and \ref{cor: combinatorial consequences} are also obtained. Finally, Section~\ref{sec:omega} deals with the arbitrary $\omega$ case and establishes Theorem~\ref{thm:omega}.
	
	\subsection{Open questions for future work}

	There are many natural open questions one can ask about $n \sin n$. The following open problem appears non-trivial.
	\begin{problem}
		Let $\omega \in \R$ with $\omega/\pi \notin \mathbb Q$. Let $(Y,\mathcal C,\nu)$ be a probability space, $S:Y \to Y$ an invertible measure-preserving transformation, and $g \in L^\infty(\nu)$. Describe the Furstenberg systems (in the terminology of  \cite{fra22fsystems}) of sequences of the form $(g(S^{\floor{n\sin(\omega n)}}y))_{n \in \N}$ for typical $y \in Y$.
	\end{problem}
	\subsection{Notation and conventions}
	We write $\norm{t}_{\T}\coloneq\min_{j\in\Z}|t-j|$ for $t\in\R$.
	
	For positive real-valued functions $f, g$ on $\R$, the notation $f \ll g$ means there exists an absolute constant $C > 0$ such that  $|f(x)|\leq Cg(x)$ for all sufficiently large $x$; subscripts on $\ll$ indicate what $C$ may depend on. Then $f\asymp g$ means $f\ll g\ll f$.
	
	For $N \in \N$, we write $[N]\coloneq\{1,\dots,N\}$. For a sequence $(a_n)_{n \in \N}$ in a Hilbert space, we use the expectation notation $\E_{n\in[N]} a_n\coloneq\frac1N\sum_{n=1}^N a_n$.
	
	All measure-preserving spaces $(X,\mathcal B,\mu)$ in this work will be assumed to be Lebesgue spaces. Given the results we are interested in proving, this assumption is without loss of generality, as we can restrict to the algebra generated by the finitely many involved functions and their iterates under $T$.
	
	\subsection*{Acknowledgments}
	The second author would like to acknowledge support from projects “3rd Call for H.F.R.I.’s Research Projects to Support Faculty Members \& Researchers” (H.F.R.I. Project Number: 24979) and the NSF Grant DMS-2247331.
	\subsection*{AI disclosure}
	Some of the main ideas for the results of the paper were obtained through interaction with generative AI tools. The results were then rewritten and reframed to showcase the main points of the paper. The authors take full responsibility for the content.
	\section{Background material}\label{sec:background}
	In this section, we recall some basic averaging tricks, as well as facts about the theory of factors, Host--Kra seminorms, and nilmanifolds. 
	\subsection{Finitary van der Corput trick and double averaging trick}
	The following lemma is a finitary version of the van der Corput trick for Hilbert spaces, which can be deduced by the same proof as in \cite{KN}, taking the Hilbert space to be $\mathbb C$. 
	\begin{lemma}\label{lem: vdC}
		Let $N \in \N$, and let $(v_j)_{j \in \N}$ be a sequence of vectors in a Hilbert space with $\norm{v_j}\leq 1$ for all $j \in \N$. Then, for every $H \in [N]$,
		\[
		\left\|\E_{n \in [N]} v_n\right\|^2 \leq 4\cdot \left(  \frac1H+\frac HN +\E_{h \in [H]}\left|\E_{n \in [N]} \langle v_{n+h},v_n \rangle\right|\right).
		\]
		
	\end{lemma}
	
	The following double averaging trick is classical:
	\begin{lemma}\label{lem:double averaging trick}
		Let $(v_m)_{m\geq1}$ be a bounded sequence in a normed space. For all $q,H,N \in \N$,
		\begin{equation*}
			\left\|\E_{m \in [N]} v_m
			-\E_{m \in [N]} \E_{k \in [H]} v_{m+qk}\right\|
			\leq\frac{2qH}{N}\sup_{m \geq 1} \norm{v_m}.
		\end{equation*}
	\end{lemma}
	\begin{proof} The first sum on the left-hand side is equal to $\E_{m \in [N]}\E_{k \in [H]} v_m$. For each $k$,
		\[
		\sum_{m=1}^N v_m - \sum_{m=1}^N v_{m+qk} = \sum_{m=1}^{qk} v_m - \sum_{m=N+1}^{N+qk} v_m 
		\]
		is bounded in norm by $2qH \sup_{m} \norm{v_m}$.
	\end{proof}
	
	\subsection{Factors and Host--Kra seminorms}\label{SS:BackgroundErgodic}
	For background on this section, one may consult \cite{EW}, \cite{Fu81}, \cite{Pe89}, or \cite{Wa82}.

	A {\bf homomorphism} from a system $(X,\mathcal B,\mu, T)$ onto a
	system $(Y, \mathcal C, \nu, S)$ is a measurable map $\pi\colon X'\to Y'$,
	where $X'$ is a $T$-invariant subset of $X$ and $Y'$ is an
	$S$-invariant subset of $Y$, both of full measure, such that
	$\mu\circ\pi^{-1} = \nu$ and $S\circ\pi = \pi\circ T$. Then we say $(Y, \mathcal C,
	\nu, S)$ is a {\bf factor} of $(X,\mathcal B,\mu, T)$.  If $\pi$ can be chosen to be injective,
	then $(X,\mathcal B, \mu, T)$ and $(Y, \mathcal C, \nu, S)$
	are {\bf isomorphic}.
	A factor can be characterized (up to isomorphism) by
	$\pi^{-1}(\mathcal C)$, which is a $T$-invariant sub-$\sigma$-algebra
	of $\mathcal B$, and conversely every $T$-invariant sub-$\sigma$-algebra of $\mathcal B$ defines a factor. By a standard abuse of terminology, we denote by the same letter the $\sigma$-algebra $\mathcal C$ and its pre-image under $\pi$. In other words, if $(Y, \mathcal C, \nu, S)$ is a factor of $(X,\mathcal B,\mu,T)$, we think of $\mathcal C$ as a sub-$\sigma$-algebra of $\mathcal B$. A factor can also be characterized (up to isomorphism) by a $T$-invariant unital $C^*$-subalgebra $\mathcal{F}$ of $L^\infty(X,\mathcal B,\mu)$, in which case $\mathcal C$ is the $\sigma$-algebra generated by $\mathcal{F}$ up to null sets, or equivalently, $L^2(X,\mathcal C,\mu)$ is the closure of $\mathcal{F}$ in $L^2(X,\mathcal B,\mu)$.
	
	Let $\mathcal C$ be a $T$-invariant sub-$\sigma$-algebra of $\mathcal B$ and $f\in L^2(\mu)$. The {\bf conditional expectation
		$\mathbb{E}(f|\mathcal C)$ of $f$ with respect to $\mathcal C$} is the
	orthogonal projection of $f$ onto $L^2(\mathcal C)$.
	It satisfies the identities
	$$
	\int_X \mathbb{E}(f|\mathcal C) \ {\rm d}\mu= \int_X f\ {\rm d}\mu, \quad
	T\,\mathbb{E}(f|\mathcal C)=\mathbb{E}(Tf|\mathcal C).
	$$

	We say that $(X,\mathcal B,\mu,T)$ is an {\bf inverse limit of a sequence of
		factors} $(X,\mathcal B_j,\mu,T)$ if $(\mathcal B_j)_{j\in\mathbb{N}}$ is an
	increasing sequence of $T$-invariant sub-$\sigma$-algebras such that
	$\bigvee_{j\in\N}\mathcal B_j=\mathcal B$ up to sets of measure
	zero.
	
	Following \cite{HK}, for every system $(X,\mathcal B,\mu,T)$ and function $f\in L^\infty(\mu)$, we inductively define the \textbf{Host--Kra seminorms} $\nnorm{f}_{T,\ell} = \nnorm{f}_\ell$, $\ell \in \N$, as follows. Set
	$$
	\nnorm{f}_1\coloneq \norm{\E(f|\mathcal{I}_T)}_{L^2(\mu)},
	$$
	where $\mathcal{I}_T \coloneq \{A \in \mathcal B : T^{-1}A = A\}$, and for $\ell\geq 1$, set
	\begin{equation}\label{eq: recursive gowers}
		\nnorm f_{\ell+1}^{2^{\ell+1}} \coloneq \lim_{N\to\infty}
		\E_{n \in [N]} \nnorm{\bar{f}\cdot T^nf}_{\ell}^{2^{\ell}}.
	\end{equation}
	It was shown in \cite{HK} that $\nnorm\cdot_\ell$ is a seminorm on $L^\infty(\mu)$ for every $\ell \in \N$, and it defines a factor $\mathcal Z_{\ell-1}=\mathcal Z_{\ell-1}(T)$ in the following
	manner: the $T$-invariant sub-$\sigma$-algebra $\mathcal Z_{\ell-1}$ is
	characterized by the condition
	$$
	\text{ for every } f\in L^\infty(\mu),\ \E(f|\mathcal Z_{\ell-1})=0\text{ if and
		only if } \nnorm f_{\ell} = 0.
	$$
	
	Moreover, for every $\ell\in \N$, the factor
	$\mathcal{Z}_\ell$ has a purely algebraic structure:

	\begin{theorem}[\cite{HK}]\label{T:HoKra}
		Let $(X,\mathcal B,\mu,T)$ be a system and $\ell\in \N$.  Then almost every ergodic
		component of the  factor $\mathcal{Z}_\ell(T)$ is an inverse limit of $\ell$-step
		nilsystems.
	\end{theorem}
	Hence we call $\mathcal Z_\ell$ the \textbf{$\ell$-step nilfactor} of the system. The smallest factor that is an extension of all finite step nilfactors is denoted by $\mathcal Z$ and is called the \textbf{nilfactor} of the system (note that $\mathcal Z=\bigvee_{j\in\N}\mathcal Z_j$.) The nilfactor $\mathcal Z$ is of particular interest because, as it turns out, it controls the limiting behavior in $L^2(\mu)$ of the multiple ergodic averages that will appear in the sequel.
	
	We also record the following basic properties of the Host--Kra seminorms.
	\begin{lemma}\label{lem: basic properties of seminorms}
		Let $(X,\mathcal B,\mu,T)$ be a probability measure-preserving system,
		$f\in L^\infty(\mu)$ and $\ell\in\N$. Then
		\begin{equation}\label{eq:seminorm-product}
			\nnorm{f}_{T,\ell}^2 \leq \nnorm{f\otimes\overline f}_{T\times T,\ell} \leq \nnorm{f}_{T,\ell+1}^2.
		\end{equation}
		For every integer $a\geq 0$, and for every $a\in\Z$ if $T$ is invertible, 
		$
		\nnorm{T^a f}_{T,\ell}=\nnorm{\overline f}_{T,\ell} = \nnorm{f}_{T,\ell}.
		$
	\end{lemma}
	\begin{proof}
		We prove \eqref{eq:seminorm-product} by induction on $\ell$. The base case $\ell=1$ follows from Cauchy--Schwarz and the mean ergodic theorem. For the inductive step, write $F \coloneq f \otimes \bar{f}$ and $\Delta_n f \coloneq \bar{f} \cdot T^nf$. Since $\overline F\cdot (T\times T)^nF=\Delta_n f\otimes\overline{\Delta_n f}$, the induction hypothesis applied to $\Delta_n f$ gives
		\[
		\nnorm{\Delta_n f}_{T,\ell}^{2^{\ell+1}} \leq \nnorm{\overline F\cdot (T\times T)^nF}_{T\times T,\ell}^{2^\ell} \leq \nnorm{\Delta_n f}_{T,\ell+1}^{2^{\ell+1}}.
		\]
		Averaging over $n\in[N]$ and letting $N\to\infty$, we obtain \eqref{eq:seminorm-product} for $\ell+1$ by \eqref{eq: recursive gowers}.
		
		Finally, the identities follow by induction from \eqref{eq: recursive gowers},
		since conditional expectation onto $\mathcal I_T$ commutes with
		$T^a$ and complex conjugation, as does $\Delta_n$.
	\end{proof}

		\subsection{Nilmanifolds}\label{SS:nilmanifolds}
		Let $G$ be a topological group with identity element $e_G$. 
		Given $A, B \subset G$, we write $[A,B]$ for the subgroup of $G$ generated by the commutators $\{aba^{-1}b^{-1} : a \in A, b \in B\}$. The \textbf{lower central series} for $G$ is defined recursively via $G_1\coloneq G$ and $G_{k+1}\coloneq [G, G_k]$ for $k\in \N$. A group $G$ is \textbf{nilpotent} if $G_k=\{e_G\}$ for some $k \in \N$.
		\begin{definition} Let $G$ be a nilpotent Lie group and $\Gamma \subset G$ a discrete
			cocompact subgroup. The compact homogeneous space $X\coloneq G/\Gamma$ is called a \textbf{nilmanifold}.
		\end{definition}
		Note that $G$ acts on $X$ by left translation defined, for each $b \in G$, by $T_b(g\Gamma)\coloneq (bg)\Gamma$ for all $g \in G$. For each $b \in G$, we call $T_b$ a \textbf{niltranslation}. We use the notation $m_X$ for the normalized Haar measure on $X$, that is, the unique probability measure that is invariant under the action of $G$ by niltranslations and defined on the Borel $\sigma$-algebra of $X$. 
		
		It is known that a niltranslation $T_b$ is ergodic with respect to $m_X$ if and only if the sequence $(b^n\Gamma)_{n \in \N}$ is dense in $X$. When the nilmanifold $X$ is implicit, we abuse notation by referring to the niltranslation $T_b$ simply as the element $b \in G$. It can be shown that if $b \in G$ is ergodic, then for every $x \in X$ the sequence $(b^nx)_{n \in \N}$ is \textbf{equidistributed} in $X$, i.e., for every $f \in C(X)$, we have
		\[
		\lim_{N \to \infty} \E_{n \in [N]} f(b^nx) = \int_X f \ {\rm d}m_X
		.\]
		A prototypical example of a nilmanifold is the following:
		\begin{example}[Heisenberg nilmanifold]\label{Ex1}
			Let $G$ be the nilpotent group of upper unitriangular matrices, i.e.,
			\[
			G\coloneq \left\{\begin{pmatrix} 1& x& z\\ 0& 1& y\\0& 0 & 1\end{pmatrix} : x,y,z \in \R \right\},
			\]
			and let $\Gamma$ be the discrete cocompact subgroup of $G$ obtained by further requiring $x,y,z \in \Z$. Then $G/\Gamma$ is a nilmanifold, and it can be shown that a niltranslation
			$\left(\begin{smallmatrix} 1& x & z\\ 0& 1& y\\0& 0 & 1\end{smallmatrix}\right)$ is ergodic
			if and only if the numbers $1$, $x$, and $y$ are rationally independent.
		\end{example}
		Let $G$ be a connected and simply connected nilpotent Lie group and
		$\exp\colon \mathfrak{g}\to G$ be the exponential map, where $\mathfrak{g}$ is the
		Lie algebra of $G$. It is well known that, under these assumptions on $G$, the exponential
		map is a bijection. For $b\in G$ and $s\in\R$, 	define the element $b^s \coloneq \exp(s\xi) \in G$, where $\xi\in \mathfrak{g}$ is such that $\exp(\xi)=b$.

		We will make use of the following facts.
		
		First, if $G$ is a connected and simply connected nilpotent Lie group, then, for $b\in G$, the map $s \mapsto b^s$ is continuous, and, for $s,t\in \R$, one has the identities $b^{s+t}=b^{s}\cdot b^{t}$ and $(b^{s})^{t}=b^{st}$, along with 
		\begin{equation} \label{eq: conjugation identity} (g^{-1}bg)^s = g^{-1}b^sg
		\end{equation} for all $g \in G$.
		
		Second, Ratner's theorem in the nilpotent case shows the following (cf. \cite{ratner91}). Let $X=G/\Gamma$ be a nilmanifold. Then, for every $b\in G$, the closure of $\{b^n\Gamma : n\in\N\}$ is of the form $H/\Delta$, where $H$ is a closed subgroup of $G$ that contains $b$ and $\Delta \coloneq H\cap \Gamma$ is a discrete cocompact subgroup of $H$. Moreover, the sequence $(b^n\Gamma)_{n\in\N}$ is equidistributed in this closure. Furthermore, if $G$ is connected and simply connected and $b\in G$, then the closure of $\{b^s\Gamma : s\in\R\}$ has the form $H/\Delta$, where $H$ is now a closed connected and simply connected subgroup of $G$ that contains $\{b^s : s \in \R\}$ and $\Delta = H\cap \Gamma$ is again a discrete cocompact subgroup of $H$. 
		
		Third, consider the following change of base point. By the identity $b^{n}g=g(g^{-1}bg)^{n}$ for all $b,g \in G$ and $n \in \N$, Ratner's theorem implies that the nil-orbit $(b^ng\Gamma)_{n\in\N}$ is equidistributed in $g\cdot \overline{\{ (g^{-1}bg)^{n}\Gamma : n \in \N \}}$. A similar formula holds when $G$ is connected and simply connected and the integer parameter $n$ is replaced by the real parameter $s$ (using \eqref{eq: conjugation identity}).
		
		Finally, we recall some equidistribution results for polynomial sequences on nilmanifolds.
		
		Let $G$ be a nilpotent group. A sequence $g : \N\to G$ of the form $g(n) \coloneq a_1^{p_1(n)} \cdots  a_k^{p_k(n)}$, where $a_1,\dotsc, a_k\in G$ and $p_1,\dotsc, p_k$ are polynomials taking integer values at integers, is called a \textbf{polynomial sequence} in $G$. If $g$ admits a representation in which the maximum degree of the $p_i$ is at most $d$, we say that the \textbf{degree} of $g(n)$ is at most $d$. A \textbf{polynomial sequence on the
			nilmanifold} $X=G/\Gamma$ is a sequence of the form $(g(n)\Gamma)_{n\in\N}$, where $g : \N\to G$ is a polynomial
		sequence in $G$.
		
		\begin{definition}
			Let $X=G/\Gamma$ be a nilmanifold. The \textbf{horizontal torus} is
			defined to be the compact abelian group $Z \coloneq G/([G,G]\Gamma)$. 
		\end{definition}
		If $X$ is connected, then $Z$ is isomorphic to some finite dimensional torus $\T^\ell$. We write $\operatorname{pr}_X\colon X\to Z$ for the natural projection map.
		
		Leibman's equidistribution theorem (cf. \cite{leibman05}) states that if $X = G/\Gamma$ is a nilmanifold with $G$ connected and simply connected and $(g(n))_{n\in \N}$ a polynomial sequence in $G$, then, for all $x\in X$, the sequence $(g(n)x)_{n\in\mathbb{N}}$ is equidistributed in a finite union of sub-nilmanifolds of $X$. Moreover, the same sequence is equidistributed in $X$ if and only if $(\operatorname{pr}_X(g(n)x))_{n\in\mathbb{N}}$ is equidistributed in $Z$.
		
		Below, it will be useful to have a quantitative version, obtained by Green and Tao in \cite{GT}, of this second statement. First, we review some notions introduced in \cite{GT}.
		
		Let $X = G/\Gamma$ be a nilmanifold. A \textbf{horizontal character} $\chi\colon G\to S^1$ is a continuous homomorphism into the multiplicative group $S^1 \subset\mathbb C$ that satisfies $\chi(g\gamma)=\chi(g)$ for every $\gamma\in\Gamma$. Since every character annihilates $G_2$, every horizontal character factors
		through $Z$ and therefore can be thought of as a character of the horizontal
		torus. When $X$ is connected, $Z$ is identifiable with a finite dimensional torus
		$\T^\ell$, so $\chi$ can also be thought
		of as a character of $\T^\ell$, in which case there exists a unique
		$\kappa\in\Z^\ell$ such that $\chi(t+\Z^\ell)=e(\kappa\cdot t)$, where $e(t)\coloneq\exp(2\pi i t)$ and $\cdot$
		denotes the usual inner product.
		We refer to $\kappa$ as the
		\textbf{frequency} of $\chi$ and $\norm{\chi} \coloneq |\kappa|$ as the \textbf{frequency magnitude} of $\chi$.
		
		\begin{example}
			Let $X$ be the Heisenberg nilmanifold in Example~\ref{Ex1}. The map $\chi \colon G\to S^1$ given by $\chi \left(\begin{smallmatrix} 1& x& z\\ 0& 1& y\\0& 0 & 1\end{smallmatrix}\right) \coloneq e(kx+k'y)$,
			where $k,k'\in\Z$, is a horizontal character of $G$. The map
			$\phi\left(\begin{smallmatrix} 1& x& z\\ 0& 1& y\\0& 0 & 1\end{smallmatrix}\right)
			\coloneq (x+\Z,y+\Z)$ induces an identification of the
			horizontal torus with $\T^2$.  Under this identification, $\chi = \tilde{\chi}\circ \phi$, where $\tilde{\chi}(x+\Z, y+\Z) \coloneq e(kx+k'y)$ is a character on $\T^2$.
		\end{example}
		
		Let $\chi$ be a horizontal character and $g\colon\Z\to G$ a polynomial sequence. Then, for some real polynomial $p$, we have $\chi(g(n))=e(p(n))$. Write $p(n)=\sum_{i=0}^k\binom{n}{i}\alpha_i$ in the binomial basis. For $N\in\N$, define the smoothness norm
		\begin{equation}\label{eq: norms on horizontal characters}
			\norm{\chi(g(n))}_{C^\infty[N]}
			\coloneq \norm{e(p(n))}_{C^\infty[N]}
			\coloneq \max_{1\leq i\leq k} N^i\norm{\alpha_i}_{\T},
		\end{equation}
		where the maximum is taken to be zero if $p$ is constant. This definition is independent of the choice of $p$, since two such polynomials differ by an integer-valued polynomial, whose coefficients
		in the binomial basis are integers.
		
		\begin{definition}
			Let $X = G/\Gamma$ be a nilmanifold and $g : \Z \to G$ be a polynomial sequence. Given $N\in\N$, a finite sequence $(g(n)\Gamma)_{n \in [N]}$ is said to be $\delta$-\textbf{equidistributed} if
			$$
			\left|\E_{n \in [N]} F(g(n)\Gamma)-\int_{X}F \ dm_X\right|\leq
			\delta \norm{F}_{\text{Lip}(X)}
			$$
			for every Lipschitz function $F\colon X\to \mathbb C$, where
			$$
			\norm{F}_{\text{Lip}(X)} \coloneq \norm{F}_\infty+ \sup_{x \neq y\in X}\frac{|F(x)-F(y)|}{d_X(x,y)}
			$$
			for some appropriate metric $d_X$ on $X$. (In our application for connected $X$, any smooth Riemannian metric will do. The choice affects the exact values of $\delta$ and $M$ in the theorem below, but not the statement itself.)
		\end{definition}
		\noindent We now state the equidistribution result that we shall need. It is a direct consequence
		of \cite[Theorem 2.9]{GT}. Some extra information that we will not use has been omitted. We write $\operatorname{pr}_G(g)\coloneq\operatorname{pr}_X(g\Gamma)$ for $g\in G$.
		\begin{theorem}[Green--Tao]\label{T:GT}
			Let $X=G/\Gamma$ be a nilmanifold with $G$ connected and simply
			connected, and  $d\in\N$. Then, for every small enough $\delta>0$ there exists  $M=M_{X,d,\delta}\in \R$ with the following property:
			For every $N\in\N$, if $g\colon \Z\to G$ is a polynomial sequence of degree at most $d$ such that the finite sequence $(g(n)\Gamma)_{n \in [N]}$ is not $\delta$-equidistributed, then for some non-trivial horizontal character
			$\chi$ with  $\norm{\chi}\leq M$  we have
			\begin{equation*}
				\norm{\chi( g(n))}_{C^\infty[N]}\leq  M,
			\end{equation*}
			where $\chi$ factors through a character of the horizontal torus $Z=\T^\ell$, applied to the polynomial sequence $\operatorname{pr}_G(g(n))$ in $\T^\ell$.
		\end{theorem}

		\section{Polynomialization of $n \sin n$}\label{sec:approximation}
		
		We describe here a new method to approximate by a polynomial the oscillatory term $n \sin n$ in the averages under consideration in this article. In this section, Lemma~\ref{lem:cf scales} provides some input from the theory of continued fractions, and the key Lemma~\ref{lem: polynomialization} supplies the polynomial approximation for Theorems~\ref{thm:convergence}~and~\ref{thm:equidistribution}.
		
		To be more specific, we will approximate $n \sin n$ by a cubic Taylor polynomial, but only at convenient values of $n$. The chosen values form an arithmetic progression with base point belonging to a good set defined below, with length a parameter $H$, and with step $q$, where $q$ is the denominator of a continued fraction convergent of $1/(2\pi)$. Both $H$ and $q$ are chosen in Lemma~\ref{lem:cf scales}.
		
		Fix $\rho,\eta\in(0,1)$ and $N \in \N$, and define the set of \textbf{good base points}
		by
		\begin{equation}\label{eq:good-bases}
			\mathcal G_N(\rho,\eta)
			\coloneq\{m\in[\rho N,N]\cap\Z:|\cos m|\geq\eta\}.
		\end{equation}
		A base $m \in [N]$ outside $\mathcal G_N(\rho,\eta)$ satisfies $m<\rho N$ or $|\cos m|<\eta$. By equidistribution of $\frac{n}{2\pi} \bmod 1$, the latter set has limiting proportion
		\[
		\lim_{N \to \infty} \E_{n \in [N]} \mathds{1}_{(-\eta,\eta)}(\cos n) = \int_0^1 \mathds{1}_{(-\eta,\eta)}(\cos 2\pi x) \ {\rm d}x = 
		\frac{2\arcsin \eta}{\pi}.
		\]
		Therefore,
		\begin{equation}\label{eq:bad-bases}
			\limsup_{N\to\infty}
			\frac{|[N] \smallsetminus\mathcal G_N(\rho,\eta)|}{N}
			\leq\rho+\frac{2\arcsin\eta}{\pi}.
		\end{equation}
		At an appropriate moment, we will send both $\rho$ and $\eta$ to $0$.
		
		We now prepare to prove Lemma~\ref{lem:cf scales}.
		
		\begin{definition}\label{def:irrexp}
			The \textbf{irrationality exponent} $\mu_{\mathrm{irr}}(\alpha)$ of $\alpha \in \R$ is defined to be
			\[
			\sup\left\{ \gamma > 0: 0<\left| \alpha-\frac{p}{q}\right|<q^{-\gamma}   \text{ has infinitely many coprime solutions } p \in \Z,q \in \N\right\}.
			\]
		\end{definition}
		\noindent It is well known that $\mu_{\mathrm{irr}}(\alpha) \geq 2$ for all irrational $\alpha$. Moreover, equality holds for almost all $\alpha \in \R$ by an application of the Borel--Cantelli lemma (see, for example, \cite[Theorem~E.3]{B12}). 
		
		In order to ease the exposition, we will assume the result from \cite{oaipi} that $\mu_{\mathrm{irr}}(\pi)=2$. The argument may also be carried out using the bound $\mu_{\mathrm{irr}}(\pi) < 8$ from \cite{ZZ}, but it is more complicated. In Section~\ref{sec:omega}, we show how to adapt the argument to handle the averages with $n \sin(\omega n)$, where $\omega \in \R$ satisfies $\omega/\pi \not\in\Q$. In particular, some care will be needed when $\omega/\pi$ is Liouville (i.e. has infinite irrationality exponent) that is not needed to handle the $\omega = 1$ case.
		
		\begin{lemma}\label{lem:cf scales}
			For each sufficiently large $N\in\N$, let $p\in\Z$, $q\in\N$ and $\eps$ satisfy
			\begin{equation}\label{eq: cf parameters}
				1\leq q\leq N^{2/5},\qquad
				\eps\coloneq q-2\pi p,\qquad
				0<|\eps|\ll N^{-2/5}.
			\end{equation}
			Let $H\coloneq\floor{N^{1/12}}$. Then $qH \leq N^{29/60}$, and, as $N \to \infty$,
			\begin{equation}\label{eq: sizes of cf error and denominator}
				|\eps|=N^{-2/5+o(1)},\qquad
				\frac{q}{N|\eps|}\leq N^{-1/5+o(1)}.
			\end{equation}
		\end{lemma}
		\begin{remark}
			For every sufficiently large $N$, the Dirichlet approximation theorem applied to $1/(2\pi)$ gives integers $p,q$ satisfying \eqref{eq: cf parameters}, so the lemma has content.
		\end{remark}
		
		\begin{proof}
			For every $\kappa>0$, there exists $c_\kappa>0$ such that, for all $p\in\Z$ and $q\in\N$,
			\[
			|q-2\pi p|<1 \; \text{ implies } \; |q-2\pi p|\geq c_\kappa q^{-1-\kappa}.
			\]
			Indeed, since $\mu_{\mathrm{irr}}(\pi)=2$, only finitely many reduced fractions $a/b$ satisfy $|\pi-a/b|<b^{-2-\kappa}$, so there exists $\tilde{c}_\kappa>0$ such that $|\pi-a/b|\geq\tilde{c}_\kappa b^{-2-\kappa}$ for every $a\in\Z$, $b\in\N$. Therefore, since $|q-2\pi p|<1$ implies $p\asymp q$, we have
			\[
			|q-2\pi p|=2p\left|\pi-\frac{q}{2p}\right|\geq\tilde{c}_\kappa(2p)^{-1-\kappa}\gg_\kappa q^{-1-\kappa}.
			\]
			Combining this bound with \eqref{eq: cf parameters} gives $|\eps|\geq c_\kappa N^{-(2/5)(1+\kappa)}$ for every $\kappa>0$. Together with the upper bound in \eqref{eq: cf parameters}, this yields $|\eps|=N^{-2/5+o(1)}$. The other two estimates follow from $q\leq N^{2/5}$ and $H\leq N^{1/12}$.
		\end{proof}
		
		We now state and prove the important polynomialization lemma. For a reason that will become apparent in the applications of this lemma (see the hypotheses of Lemma~\ref{lem:polynomial-flow}), it is crucial that the leading coefficients of the involved cubic Taylor polynomials both decay and, when scaled by $H^3$, blow up---the exact values of the exponents are not important. The latter condition can be false if we do not work with good base points.
		
		\begin{lemma}\label{lem: polynomialization}
			Let $N\in\N$ be large enough, let $q$, $\eps$, and $H$ be as in Lemma~\ref{lem:cf scales}, and let $\rho,\eta \in (0,1)$. For $m\in\mathcal G_N(\rho,\eta)$, let $P_m(k)$ be the cubic Taylor polynomial at $k=0$ of $\psi_{m}(k)\coloneq (m+qk)\sin(m+\eps k)$, and write $A_m$ for its leading coefficient. Then
			\begin{equation}\label{eq:cubic-error}
				\max_{\substack{m\in\mathcal G_N(\rho,\eta)\\ k \in [H]}}
				|(m+qk)\sin(m+qk)-P_m(k)|
				\leq N^{-4/15+o(1)}.
			\end{equation}
			Moreover, uniformly for $m\in\mathcal G_N(\rho,\eta)$,
			\begin{equation}\label{eq:cubic approx size of leading coeff}
				|A_m|\asymp_{\rho,\eta}N|\eps|^3=N^{-1/5+o(1)},\qquad
				H^3|A_m|=N^{1/20+o(1)}.
			\end{equation}
		\end{lemma}
		\begin{remark}
			Notice that if $k \in \Z$, then 
			$\sin(m+qk)=\sin(m+\eps k)$, so the Taylor polynomial of $\psi_{m}$ will properly approximate the quantity in \eqref{eq:cubic-error}. The use of $\eps$ in the definition of $\psi_m$ is ultimately what makes the whole polynomialization method possible, because the higher-order derivatives of $\psi_m$ are controlled by powers of $\eps$.
		\end{remark}
		
		\begin{proof}
			Taylor's remainder theorem and Lemma~\ref{lem:cf scales} give, uniformly for $m \in \mathcal G_N(\rho,\eta)$ and $k \in [H]$,
			\[
			\begin{aligned}
				|(m+qk)\sin(m+qk)-P_m(k)|
				&\ll \sup_{c \in [0,H]}|\psi_{m}^{(4)}(c)| H^4 \\
				& \ll(N+qH)|\eps|^4H^4+q|\eps|^3H^4\\
				&\ll N(|\eps|H)^4=N^{-4/15+o(1)},
			\end{aligned}
			\]
			where the last inequality follows by the second inequality in \eqref{eq: sizes of cf error and denominator}. This proves \eqref{eq:cubic-error}.

			We compute
			\begin{equation}\label{eq:cubic-leading expression}
				A_m=\frac{\psi_{m}'''(0)}{6}=-\frac{m\eps^3}{6}\cos m-\frac{q\eps^2}{2}\sin m.
			\end{equation}
			Again by $q/(N|\eps|) = o(1)$, the second term in \eqref{eq:cubic-leading expression} is $o(N|\eps|^3)$. Since we have ensured $m\geq\rho N$ and $|\cos m|\geq\eta$, this proves the first estimate in \eqref{eq:cubic approx size of leading coeff}. The second follows from $H=N^{1/12+o(1)}$.
		\end{proof}
		
		\section{Proof of Theorem~\ref{thm:equidistribution}: equidistribution on nilmanifolds}\label{sec:proof of Thm 2}
		The purpose of this section is to prove the equidistribution of the sequence $\floor{n\sin n}$ on an arbitrary finite-step nilmanifold.  Our proof has two main ingredients, namely, the good polynomialization of sine (Lemma~\ref{lem: polynomialization}) and  an equidistribution lemma for variable polynomials with suitable conditions on their leading coefficients. The latter we now prove, following the method of \cite[Lemma~4.5]{F09}. Key to the argument is Theorem~\ref{T:GT}.
		\begin{lemma}\label{lem:polynomial-flow}
			Let $X=G/\Gamma$ be a nilmanifold, with $G$ connected and simply connected, and suppose that the flow $b^t$ has a dense orbit in $X$. Let $d \in \N$, let $(H_n)$ be a sequence in $\N$ with $H_n \to \infty$, and for each $N \in \N$, let $\mathcal P_N$ be a
			nonempty family of real polynomials of degree $d$. If
			\begin{equation}\label{eq:flow-coefficients}
				\sup_{P\in\mathcal P_N}|A(P)|\longrightarrow0
				\quad\text{and}\quad
				\inf_{P\in\mathcal P_N}H_N^d|A(P)|\longrightarrow\infty,
			\end{equation}
			where $A(P)$ denotes the leading coefficient of $P$, then for all $x\in X$ and $F\in C(X)$,
			\begin{equation}\label{eq: sup bound families poly}
				\sup_{P\in\mathcal P_N}
				\left|\E_{k \in [H_N]} F(b^{P(k)}x)-\int_X F\,dm_X\right|
				\longrightarrow0.
			\end{equation}
		\end{lemma}

		\begin{proof}
			By the Stone-Weierstrass theorem, Lipschitz functions form a dense algebra in $C(X)$, so it suffices to prove \eqref{eq: sup bound families poly} for Lipschitz $F$. Without loss of generality, assume both $\int_X F \ {\rm d}m_X=0$ and $\norm{F}_{\text{Lip}} = 1$. Suppose to the contrary that \eqref{eq: sup bound families poly} were false. Then there would exist a fixed sufficiently small $\delta>0$ and polynomials $p_N\in\mathcal P_N$ such that
			\[
			\left| \E_{k \in [H_N]} F(b^{p_N(k)}x)\right| > \delta
			\]
			for a suitable subsequence, which, abusing notation, we still denote by $N$ (in the rest of this argument, $N$ tends to infinity along this subsequence). Write the sequence $b^{p_N(k)}$ as
			\[
			b^{p_N(k)}=b_{0,N}b_{1,N}^k\ldots b_{d,N}^{k^d}
			\]
			for suitable choices of $b_{j,N}$ with $j=0,1,\dots,d$. This implies that $b^{p_N(k)}$ is a polynomial sequence in $G$ (recall the definition from Section~\ref{SS:nilmanifolds}).
			
			Write $x \coloneq h\Gamma$. Then $g_N(k)\coloneq b^{p_N(k)}h$ is also a polynomial sequence of degree at most $d$, and $g_N(k)\Gamma=b^{p_N(k)}x$. Since $G$ is connected and simply connected and $\delta$ can be chosen to be small enough, we can apply Theorem~\ref{T:GT} to $g_N$, so there exists $M>0$ (depending on $\delta$, $X$, $d$, and the fixed function $F$, but nothing else) and, for each such $N$, a non-trivial horizontal character $\chi=\chi_N$ with $\norm{\chi} \leq M$ and $\norm{\chi(g_N(k))}_{C^{\infty}[H_N]}\leq M$. Since $\chi(g_N(k))=\chi(b^{p_N(k)})\chi(h)$ and the constant factor $\chi(h)$ does not affect the $C^{\infty}[H_N]$ seminorm, we have
			\begin{equation} \label{eq: horizontal character bound for contradiction}
				\norm{\chi(b^{p_N(k)})}_{C^{\infty}[H_N]} \leq M.
			\end{equation}
			Next, consider the projection $\operatorname{pr}_G:G \to \T^\ell,$ where $\T^\ell$ is the horizontal torus. The unique lift to $\R^\ell$ of $t\mapsto\operatorname{pr}_G(b^t)$ taking $0$ to $0$ has the form $t\mapsto(t\beta_1,\dots,t\beta_\ell)$ for some real $\beta_1,\dots,\beta_\ell$. Because the flow $b^t$ by assumption has a dense orbit in $X$, its projection has a dense orbit in the horizontal torus, and hence $\sum_{j=1}^\ell s_j\beta_j\ne0$ for every nonzero $(s_1,\dots,s_\ell)\in\Z^\ell$. Thus $\operatorname{pr}_G(b^t)=(t\beta_1,\dots,t\beta_\ell) \bmod {\Z^\ell}$ for all $t \in \R$, so
			\[
			\chi(b^{p_N(k)})=e\bigl(p_N(k)\sum_{j=1}^\ell s_j\beta_j\bigr)
			\]
			for some $s_1,\dotsc, s_\ell \in \Z$ with $0<\max_{1 \leq j \leq \ell} |s_j| \leq M$. Now, recalling \eqref{eq: norms on horizontal characters}, we deduce
			\begin{equation} \label{eq: hor character norm bound contra}
				\norm{\chi(b^{p_N(k)})}_{C^{\infty}[H_N]} \geq H_N^d \norm{A(p_N)\beta}_{\T},
			\end{equation}
			where $\beta \neq 0$ belongs to the set
			\[
			\bigl\{ d! \sum_{j=1}^\ell s_j\beta_j : (s_1,\ldots,s_\ell)\in\Z^\ell,\ 0<\max_j |s_j|\leq M\bigr\}.
			\]
			Since this set is finite, we may pass to a further subsequence of $N$ on which $\beta$ is fixed. However, by the first condition in \eqref{eq:flow-coefficients}, it follows that $\norm{A(p_N)\beta}_{\T}=|A(p_N)\beta|$ for large enough $N$, whence \eqref{eq: horizontal character bound for contradiction} and \eqref{eq: hor character norm bound contra} imply
			\[
			H_N^d|A(p_N)\beta| \leq M,
			\]
			contradicting the second condition in \eqref{eq:flow-coefficients}.
		\end{proof}
		
		We first prove the following ``bracketless'' version of Theorem~\ref{thm:equidistribution}.
		\begin{proposition}\label{prop: bracketless equi thm}
			Let $X=G/\Gamma$ be a nilmanifold with $G$ connected and simply connected. For every one-parameter subgroup $b^t$ and every $x\in X$, the sequence $(b^{n\sin n}x)_{n\in\N}$ is equidistributed in $\overline{\{b^t x:t\in\R\}}$ with respect to its Haar probability
			measure.
		\end{proposition}
		
		\begin{proof}
			By the orbit-closure description and change-of-base-point formula in Section~\ref{SS:nilmanifolds}, we may replace $X$ by $\overline{\{b^t x:t\in\R\}}$, represented using a connected and simply connected nilpotent Lie group. After relabeling, we may assume that $b^t$ has a dense orbit in $X$.
			
			It suffices to show that for all $F\in C(X)$ with $\int_X F\,{\rm d}m_X=0$,
			\begin{equation}\label{sts 1}
				\lim_{N\to\infty} \left|\E_{n\in[N]} F(b^{n\sin n}x)\right|=0.
			\end{equation}
			Fix $\rho,\eta \in (0,1)$. For each sufficiently large $N$, take $q$, $\eps$, and $H$ as in Lemma~\ref{lem: polynomialization} and, for each $m \in \mathcal{G}_N(\rho,\eta)$, let $P_m$ be the cubic polynomial defined there. By \eqref{eq:cubic approx size of leading coeff}, the hypotheses of Lemma~\ref{lem:polynomial-flow} hold. Hence, we obtain, for all $x \in X$,
			\begin{equation} \label{eq:consequence of lpf}
				\max_{m\in\mathcal G_N(\rho,\eta)} \left|\E_{k\in[H]} F(b^{P_m(k)}x)\right| \longrightarrow 0
			\end{equation} 
			as $N\to\infty$. Since the flow action is continuous and $X$ is compact,
			\[
			\sup_{y\in X}|F(b^ty)-F(y)| \longrightarrow 0 \qquad\text{as }t\to0.
			\]
			Take $y \coloneq b^{P_m(k)}x$ and $t \coloneq (m+qk)\sin(m+qk)-P_m(k)$. By \eqref{eq:cubic-error}, $t\to0$ uniformly for $m\in\mathcal G_N(\rho,\eta)$ and $k\in[H]$. Thus, replacing $F(y)$ by $F(b^ty)$ in \eqref{eq:consequence of lpf} changes it by $o(1)$, uniformly in $m$, and we obtain
			\begin{equation}\label{eq:uniform bound on block averages flow}
				\max_{m\in\mathcal G_N(\rho,\eta)} \left|\E_{k\in[H]} F\big(b^{(m+qk)\sin(m+qk)}x\big)\right| \longrightarrow 0
			\end{equation}
			as $N\to\infty$. Next, apply Lemma~\ref{lem:double averaging trick} to the sequence $v_m \coloneq F(b^{m\sin m}x)$. Since $qH=o(N)$ by Lemma~\ref{lem:cf scales}, splitting the resulting average over $m$ according to whether $m\in\mathcal G_N(\rho,\eta)$ and using \eqref{eq:bad-bases} and \eqref{eq:uniform bound on block averages flow} yields
			\[
			\limsup_{N\to\infty} \left|\E_{n\in[N]}F(b^{n\sin n}x)\right| \leq \left(\rho+\frac{2\arcsin\eta}{\pi}\right)\norm{F}_{\infty}.
			\]
			Letting $\rho,\eta \to 0$ completes the proof of \eqref{sts 1}.
		\end{proof}
		
		In order to upgrade the previous proposition to a proof of Theorem~\ref{thm:equidistribution}, we need the following result from Frantzikinakis \cite{F09}:
		\begin{lemma}[{\cite[Lemma~4.1]{F09}}] \label{lem: bracket reduction nilf}
			Let $(t_n)_{n \in \N}$ be a sequence of real numbers such that for every nilmanifold $X=G/\Gamma$ with $G$ connected and simply connected and every $b \in G$, the sequence $(b^{t_n}\Gamma)_{n \in \N}$ is equidistributed in $ \overline{(b^s\Gamma)}_{s \in \R}$. Then for every nilmanifold $X=G/\Gamma$, every $b \in G$ and $x \in X$, the sequence $(b^{\floor{t_n}}x)_{n \in \N}$ is equidistributed in $\overline{\{b^nx\}}_{n \in \N}$.
		\end{lemma}
		Theorem~\ref{thm:equidistribution} is now immediate:
		\begin{reptheorem}{thm:equidistribution}
			Let $X=G/\Gamma$ be a finite step nilmanifold, $g\in G$, and $x\in X$. Then, for every $F\in C(X)$,
			\begin{equation*}
				\lim_{N\to\infty}\frac1N\sum_{n=1}^N F(g^{\floor{n \sin n}}x) \ = \ \lim_{N\to\infty}\frac1N\sum_{n=1}^N F(g^n x)\,.
			\end{equation*}
			Equivalently, $(g^{\floor{n \sin n}}x)_{n\in \N}$ is equidistributed in $\overline{\{g^n x:n\in\Z\}}$ with respect to the Haar measure.
		\end{reptheorem}
		\begin{proof}
			By Proposition~\ref{prop: bracketless equi thm}, the hypothesis of Lemma~\ref{lem: bracket reduction nilf} holds. The lemma does it.
		\end{proof}
		\begin{corollary}\label{cor:nilaverages}
			Let $T$ be a niltranslation of a nilmanifold $X$, and let $k_1,\dotsc,k_r\in\Z$. For $f_1,\dotsc,f_r\in C(X)$ and every $x\in X$,
			\begin{equation}\label{eq: manifold equid nsin}
				\lim_{N\to\infty}\E_{n \in [N]}
				\prod_{j=1}^r f_j(T^{k_j \floor{n\sin n}}x) = \lim_{N\to\infty}\E_{n \in [N]} \prod_{j=1}^r f_j(T^{k_j n}x).
			\end{equation}
			Moreover, given $f_1,\dotsc,f_r \in L^{\infty}(m_X)$, the $L^2(m_X)$ limits on the left-hand and right-hand sides of \eqref{eq: manifold equid nsin} coincide. 
		\end{corollary}
		
		\begin{proof}
			Write $T=T_b$. Apply Theorem~\ref{thm:equidistribution} on $X^r$ to the niltranslation $T_g$ with $g \coloneq (b^{k_1},\dotsc,b^{k_r})$, the point $(x,\dotsc,x)$, the function $f_1\otimes\cdots\otimes f_r$, and \eqref{eq: manifold equid nsin} follows immediately. The dominated convergence theorem gives the $L^2$ assertion in \eqref{eq: manifold equid nsin} for continuous functions. A standard approximation/density argument upgrades the statement to $f_1,\dotsc,f_r \in L^{\infty}(m_X)$.
		\end{proof}
		\begin{remark}
			By a standard approximation argument, the $L^2$ convergence assertion in the corollary above also holds on inverse limits of nilsystems.
		\end{remark}
		\section{Proof of Theorem~\ref{thm:convergence}: norm convergence}\label{sec:convergence}
		
		Here we leverage the cubic approximation obtained in Section~\ref{sec:approximation} to prove a seminorm bound for the oscillatory ergodic averages. We begin with a preparatory lemma that establishes seminorm control for families of variable polynomials with constant leading term. We will need a special case of \cite[Theorem~4.4]{DKS23}, due to Donoso, Koutsogiannis, and Sun:
		\begin{theorem}[{\cite[Theorem~4.4]{DKS23}}]
			\label{T:DKS}
			Let $d,r\in\N$. There exists $s=s(d,r)\geq2$ with the following property. Let $(X,\mathcal B,\mu,T)$ be an invertible probability measure-preserving system, let $k_1,\ldots,k_r$ be distinct nonzero integers, and let $f_1,\dotsc,f_r\in L^\infty(\mu)$. For every sequence $(R_N)_{N\in\N}$ of real polynomials with $\deg R_N<d$, if $\seminorm{f_{j_0}}_s=0$ for some $j_0\in\{1,\ldots,r\}$, then
			\[
			\lim_{N\to\infty} \sup_{|c_n| \leq 1} \Bigl\| \E_{n \in [N]} c_n \prod_{j=1}^r T^{k_j\floor{n^d+R_N(n)}}f_j \Bigr\|_2=0.
			\]
			
		\end{theorem}

		\begin{lemma}\label{lem:upgraded T:DKS}
			Let $d,r\in\N$. There exists $s = s(d,r) \geq 2$ with the following property. Let $(X,\mathcal B,\mu,T)$ be an invertible probability measure-preserving system, let $k_1,\dotsc,k_r$ be distinct nonzero integers, and let $f_1,\dotsc,f_r\in L^\infty(\mu)$. If $\seminorm{f_{j_0}}_s=0$ for some $j_0 \in \{1,\dotsc,r\}$, then
			\begin{equation}\label{eq:monic variable polys norm vanishing}
				\lim_{N\to\infty}\ 
				\sup_{\substack{R\in\R[n],\ \deg R<d\\ |c_n|\leq1}}
				\Bigl\|\E_{n \in [N]} c_n
				\prod_{j=1}^r T^{k_j\floor{n^d+R(n)}}f_j\Bigr\|_2=0.
			\end{equation}
		\end{lemma}
		
		\begin{proof}
			Let $s'=s'(d,r)$ be given by Theorem~\ref{T:DKS}, and let $s \coloneq s'+1$. On the product system, write $F_j \coloneq f_j\otimes\overline{f_j}$ for $1\leq j\leq r$. By Lemma~\ref{lem: basic properties of seminorms},
			\[
			\seminorm{F_{j_0}}_{T\times T,s'}
			\leq \seminorm{f_{j_0}}_{T,s}^2=0.
			\]
			If \eqref{eq:monic variable polys norm vanishing} were false, then we could choose $\eps_0>0$, a sequence of real polynomials $R_N$ with $\deg R_N<d$, and coefficients $|c_{N,n}|\leq1$ such that, for infinitely many $N$,
			\begin{equation}\label{eq:averages contradiction}
				\Bigl\|\E_{n\in[N]} c_{N,n}v_{N,n}\Bigr\|_2\geq\eps_0,
			\end{equation}
			where $v_{N,n} \coloneq \prod_{j=1}^r T^{k_j\floor{n^d+R_N(n)}}f_j$. By Cauchy--Schwarz and $|c_{N,n}|\leq1$,
			\begin{equation} \label{csb application}
				\Bigl\|\E_{n\in[N]} c_{N,n}v_{N,n}\Bigr\|_2^2 \leq \Bigl\|\E_{n\in[N]} v_{N,n}\otimes\overline{v_{N,n}}\Bigr\|_{L^2(\mu\otimes\mu)}.
			\end{equation}
			Since $v_{N,n}\otimes\overline{v_{N,n}}=\prod_{j=1}^r (T\times T)^{k_j\floor{n^d+R_N(n)}}F_j$, Theorem~\ref{T:DKS} applied on the product system shows that the right-hand side of \eqref{csb application} tends to zero, contradicting \eqref{eq:averages contradiction}.
		\end{proof}

		\noindent We now give the seminorm estimate that allows the reduction to the nilmanifold case.
		\begin{proposition}\label{prop:characteristic} Let $r \in \N$. There exists $s = s(r) \geq 2$ with the following property. Let $(X,\mathcal B,\mu,T)$ be an invertible probability-preserving system, let $k_1,\dotsc,k_r$ be distinct nonzero integers, and let $f_1,\dotsc,f_r\in L^\infty(\mu)$. If $\seminorm{f_{j_0}}_s=0$ for some $j_0 \in \{1,\dotsc,r\}$, then
			\[
			\lim_{N\to\infty} \Bigl\|\E_{n \in [N]}\prod_{j=1}^r T^{k_j \floor{n \sin n}}f_j\Bigr\|_2=0.
			\]
		\end{proposition}
		
		\begin{proof}
			Without loss of generality, assume $\|f_j\|_{\infty} \leq 1$ for all $j \in \{1,\dotsc,r\}$. Let $s = s(3,r)$ be as in Lemma~\ref{lem:upgraded T:DKS} when $d = 3$. Fix $0<\rho,\eta<1$. For each sufficiently large $N$, take $q$, $\eps$, and $H$ as in Lemma~\ref{lem: polynomialization}, and for each $m \in \mathcal G_N(\rho,\eta)$ (recalling \eqref{eq:good-bases} if necessary), let $A_m$ be the leading coefficient of the cubic Taylor polynomial $P_m$ defined in the same lemma. Let
			\[
			b_m\coloneq\floor{|A_m|^{-1/3}},\qquad V_m\coloneq\floor{H/b_m}.
			\]
			By \eqref{eq:cubic approx size of leading coeff}, uniformly in these $m$, we have, as $N \to \infty$,
			\begin{equation}\label{eq:normalization-lengths}
				b_m=N^{1/15+o(1)},\qquad V_m=N^{1/60+o(1)}.
			\end{equation}
			Partition $[b_m V_m]$ into progressions $b_m v+t$, where $t \in [b_m]$ and $v + 1 \in [V_m]$.
			
			\noindent For each $t\in[b_m]$, let $R_{m,t}(v)$ be the sum of the terms of degree at most two in $P_m(b_m v+t)$. \smallskip
			
			\noindent\textbf{Claim.} Let $\sigma_m\coloneq\sgn(A_m)$ and let $Q_{m,t}(v)\coloneq v^3+\sigma_m R_{m,t}(v)+\tfrac12$. For all sufficiently large $N$, all $m\in\mathcal G_N(\rho,\eta)$, all $t\in[b_m]$, and all $v+1\in[V_m]$, we have
			\[
			\floor{(m+q(b_m v+t))\sin(m+q(b_m v+t))}
			=\sigma_m\floor{Q_{m,t}(v)}+c_{m,t}(v),
			\qquad c_{m,t}(v)\in\{-1,0\}.
			\]
			
			Indeed, let $E_m(v)\coloneq (A_m b_m^3-\sigma_m)v^3$. Then
			\begin{equation}\label{eq:normalization of leading coefficent}
				P_m(b_m v+t)=\sigma_m v^3+R_{m,t}(v)+E_m(v).
			\end{equation}
			Since $\bigl||A_m|b_m^3-1\bigr|\ll |A_m|^{1/3}$ and
			$v\ll H|A_m|^{1/3}$,
			\begin{equation}\label{eq:normalization-error}
				\sup_{v+1\in[V_m]}|E_m(v)|
				\ll H^3|A_m|^{4/3}=N^{-1/60+o(1)}.
			\end{equation}
			Since $1\leq b_m v+t\leq b_m V_m\leq H$, we may apply
			\eqref{eq:cubic-error} with $k=b_m v+t$. Combining this with
			\eqref{eq:normalization of leading coefficent} and \eqref{eq:normalization-error} gives
			\[
			(m+q(b_m v+t))\sin(m+q(b_m v+t))
			=\sigma_m v^3+R_{m,t}(v)+o(1)
			\]
			uniformly in $m,t,v$ as $N\to\infty$. The final step is routine: Since $\floor{z+1/2}$ is a nearest integer to $z$, the integer $\sigma_m\floor{Q_{m,t}(v)}$ is within $1/2$ of $\sigma_m v^3+R_{m,t}(v)$. Thus, for all sufficiently large $N$, the number $(m+q(b_m v+t))\sin(m+q(b_m v+t))$ is at distance strictly less than $1$ from this integer, hence its floor is either this integer or one less, proving the claim. \smallskip

			For each $m\in\mathcal G_N(\rho,\eta)$ and $t\in[b_m]$, the claim gives
			\begin{align*}
				&\E_{v+1\in[V_m]}
				\prod_{j=1}^r T^{k_j\floor{(m+q(b_m v+t))\sin(m+q(b_m v+t))}}f_j\\
				&\quad=\sum_{(\sigma,c)\in\{-1,1\}\times\{-1,0\}}
				\E_{v+1\in[V_m]}
				\mathbf{1}_{\{(\sigma_m,c_{m,t}(v))=(\sigma,c)\}}
				\prod_{j=1}^r T^{\sigma k_j\floor{Q_{m,t}(v)}}(T^{k_jc}f_j).
			\end{align*}
			Apply Lemma~\ref{lem:upgraded T:DKS} for each choice of $(\sigma,c)$; this is valid since $\seminorm{T^{k_{j_0}c}f_{j_0}}_s=\seminorm{f_{j_0}}_s=0$. By \eqref{eq:normalization-lengths}, $V_m\to\infty$ uniformly in $m$. Since the lemma is uniform in the lower-degree coefficients and the weights, the triangle inequality gives
			\begin{equation}\label{eq:norm vanishing on a good block} 
				\lim_{N\to\infty} \sup_{m \in \mathcal G_N(\rho,\eta), \, t \in [b_m]} \Bigl\|\E_{v+1\in [V_m]} \prod_{j=1}^r T^{k_j\floor{(m+q(b_m v+t))\sin(m+q(b_m v+t))}}f_j\Bigr\|_2=0.
			\end{equation}
			We deduce that
			\begin{equation}\label{eq: norm vanishing before double averaging}
				\lim_{N \to \infty}\sup_{m\in\mathcal G_N(\rho,\eta)} \Bigl\|\E_{k \in [H]} \prod_{j=1}^r T^{k_j\floor{(m+qk)\sin(m+qk)}}f_j\Bigr\|_2=0.
			\end{equation}
			Indeed, each $k\in[b_m V_m]$ can be written uniquely as $k=b_m v+t$ with $t\in[b_m]$ and $v+1\in[V_m]$. The average in \eqref{eq: norm vanishing before double averaging} is therefore the sum of
			\begin{align*}
				\frac{b_m V_m}{H}\E_{t\in[b_m]}\E_{v+1\in[V_m]} \prod_{j=1}^r T^{k_j\floor{(m+q(b_m v+t))\sin(m+q(b_m v+t))}}f_j
			\end{align*}
			and
			\begin{align*}
				\frac{1}{H}\sum_{k=b_m V_m+1}^{H} \,\prod_{j=1}^r T^{k_j\floor{(m+qk)\sin(m+qk)}}f_j.
			\end{align*}
			Since $b_m V_m/H\leq 1$, the first term is $o(1)$ in $L^2(\mu)$ by \eqref{eq:norm vanishing on a good block}. Since $H-b_m V_m<b_m$, the second term is $O(b_m/H)=o(1)$ in $L^2(\mu)$, uniformly in $m$, proving \eqref{eq: norm vanishing before double averaging}.

			Apply Lemma~\ref{lem:double averaging trick} in $L^2(\mu)$ to the vectors $v_n \coloneq \prod_{j=1}^rT^{k_j \floor{n \sin n}}f_j$. Since $qH=o(N)$ by Lemma~\ref{lem:cf scales}, equations \eqref{eq:bad-bases} and \eqref{eq: norm vanishing before double averaging} together imply that
			\[
			\limsup_{N\to\infty} \Bigl\|\E_{n \in [N]}\prod_{j=1}^r T^{k_j \floor{n \sin n}}f_j\Bigr\|_2 \leq\rho+\frac{2\arcsin\eta}{\pi}.
			\]
			Since $\rho, \eta$ were arbitrary, let them both go to $0$ to complete the proof.
		\end{proof}

		We now have all the ingredients to prove Theorem~\ref{thm:convergence}.
		\begin{reptheorem}{thm:convergence}
			Let $(X,\mathcal B,\mu,T)$ be an invertible probability-preserving system, $k_1,\dotsc,k_r$ be distinct nonzero integers, and $f_1,\ldots,f_r\in L^\infty(\mu)$. Then
			\begin{equation}\label{eq:comparison2}
				\lim_{N\to\infty} \left\|\frac1N\sum_{n=1}^N\prod_{j=1}^r T^{k_j \floor{n \sin n}}f_j -\frac1N\sum_{n=1}^N\prod_{j=1}^r T^{k_j n}f_j\right\|_{L^2(\mu)} \ =\ 0\,.
			\end{equation}
			In particular, the oscillatory averages converge in $L^2(\mu)$.
		\end{reptheorem}

		\begin{proof}
			By Proposition~\ref{prop:characteristic}, together with Lemma~\ref{lem:upgraded T:DKS} with $d=1$ and $R=0$, it follows that there exists some $s \in \N$ so that $\mathcal Z_s(T)$ is characteristic for both of the averages being compared in \eqref{eq:comparison2}. Therefore, we can replace each $f_j$ by $\E(f_j\mid\mathcal Z_s(T))$.
			
			Assume that $T$ is ergodic. Theorem~\ref{T:HoKra} identifies the factor $\mathcal Z_s(T)$ as an inverse limit of nilsystems. By Corollary~\ref{cor:nilaverages}, it follows that \eqref{eq:comparison2} holds, since, without loss of generality, we can work on a finite-step nilsystem. 
			
			In general, write $\mu=\int_{\Omega}\mu_\xi\,{\rm d}\lambda(\xi)$ for the ergodic decomposition of the system. Let $g_N$ denote the difference of the two averages in \eqref{eq:comparison2}. By the ergodic case, $\norm{g_N}_{L^2(\mu_\xi)}\to 0$ for $\lambda$-a.e. $\xi\in\Omega$. Since $\norm{g_N}_{L^2(\mu_\xi)}\leq 2\prod_{j=1}^r\norm{f_j}_\infty$ for $\lambda$-a.e. $\xi\in\Omega$, the dominated convergence theorem gives
			\[
			\lim_{N\to\infty}\norm{g_N}_{L^2(\mu)}^2 =\lim_{N\to\infty}\int_{\Omega}\norm{g_N}_{L^2(\mu_\xi)}^2\,{\rm d}\lambda(\xi) =0,
			\]
			completing the proof.
		\end{proof}
		\begin{proof}[Proof of  Corollaries~\ref{cor:recurrence}~and~\ref{cor: combinatorial consequences}] Take $k_j=j$ and
			$f_j=\boldsymbol1_A$ for $j=1,\dotsc,r$, in
			Theorem~\ref{thm:convergence}, and integrate against $\boldsymbol1_A$.
			Corollary~\ref{cor:recurrence} follows from Furstenberg's multiple recurrence theorem \cite{Furstenberg}, and Corollary~\ref{cor: combinatorial consequences} then follows from Furstenberg's correspondence principle \cite{Furstenberg}.
		\end{proof}
        \begin{remark}
            Since $\lfloor n \sin n \rfloor = 0$ implies $|\sin n| < 1/n$, for each $0 < \delta < 1$ the upper density of such $n$ is, by equidistribution of $n/(2\pi)$ modulo one, at most $2\arcsin(\delta)/\pi$. Thus such $n$ have density zero. The summands in Corollary~\ref{cor:recurrence} lie in $[0, 1]$ and have positive limiting average, so the set of positive returns with $\lfloor n \sin n \rfloor \neq 0$ has positive lower density.
        \end{remark}
		
		\section{Proof of Theorem~\ref{thm:omega} for general $\omega$}\label{sec:omega}
		Fix $\omega\in\R$ with $\omega/\pi\notin\Q$ and let $t_n\coloneq n\sin(\omega n)$. As in Sections~\ref{sec:proof of Thm 2}~and~\ref{sec:convergence}, it suffices to prove the following analogues of Propositions~\ref{prop: bracketless equi thm}~and~\ref{prop:characteristic}.

		\begin{proposition}\label{prop: omega bracketless equi thm}
			Let $X=G/\Gamma$ be a nilmanifold with $G$ connected and simply connected. For every one-parameter subgroup $b^t$ and every $x\in X$, the sequence $(b^{t_n}x)_{n\in\N}$ is equidistributed in $\overline{\{b^t x:t\in\R\}}$ with respect to its Haar probability measure.
		\end{proposition}

		\begin{proposition}\label{prop:omega characteristic}
			Let $r\in\N$. There exists $s=s(r)\geq 2$ with the following property. Let $(X,\mathcal B,\mu,T)$ be an invertible probability-preserving system, let $k_1,\dotsc,k_r$ be distinct nonzero integers, and let $f_1,\dotsc,f_r\in L^\infty(\mu)$. If $\seminorm{f_{j_0}}_s=0$ for some $j_0\in \{1,\dotsc, r\}$, then
			\[
			\lim_{N\to\infty}\Bigl\|\E_{n\in[N]}\prod_{j=1}^r T^{k_j\floor{t_n}}f_j\Bigr\|_2=0.
			\]
		\end{proposition}

		The difficulty in adapting the argument of Section~\ref{sec:approximation} is that $\omega/(2\pi)$ may be a Liouville number. If the rational approximation is too good, the cubic coefficient of the Taylor polynomial may be too small for Lemma~\ref{lem:polynomial-flow} to apply. In this case, however, a linear approximation will suffice. 

		\subsection{Cubic and linear approximations}
		For each $N\in\N$, Dirichlet's approximation theorem applied to $\omega/(2\pi)$ gives coprime integers $p,q$ such that
		\begin{equation}\label{eq:omega cf parameters}
			1\leq q\leq N^{2/5},\qquad \eps\coloneq q\omega-2\pi p,\qquad 0<|\eps|\ll N^{-2/5}.
		\end{equation}
		Since $\omega/(2\pi)$ is irrational, we have $q\to\infty$. For $m\in[N]$ and $k\in\N$,
		\begin{equation}\label{identity for tmqk}
		t_{m+qk}=(m+qk)\sin(\omega m+\eps k).
		\end{equation}
		Let $P_m$ be the cubic Taylor polynomial at $k=0$ of the function on the right-hand side of \eqref{identity for tmqk}. As in \eqref{eq:cubic-leading expression}, the coefficient of $k^3$ in $P_m$ is
		\begin{equation}\label{eq:omega cubic coefficient}
			A_m \coloneq -\frac{\eps^2}{6}\bigl(m\eps\cos(\omega m)+3q\sin(\omega m)\bigr).
		\end{equation}
		Let
		\[
		B\coloneq |\eps|^2(q+N|\eps|),\qquad W_N\coloneq N^{1/100}.
		\]
		By \eqref{eq:omega cf parameters}, $|A_m|\ll B\ll N^{-1/5}$. Whereas in Lemma~\ref{lem:cf scales} we had $q=o(N|\eps|)$, here the two terms in \eqref{eq:omega cubic coefficient} may be comparable, so we must also account for possible cancellation.

We now explain how to choose between the cubic and linear approximations according to the size of $|\eps|$. The smaller $|\eps|$ is, the more difficult it becomes to apply the cubic argument of Section~\ref{sec:approximation}, but the better a linear approximation we obtain.

For the cubic approximation, to apply Lemma~\ref{lem:polynomial-flow} on progressions of length $H$ with $|A_m|\asymp B$, we need $H^3B\to\infty$, while Lemma~\ref{lem:double averaging trick} requires $qH=o(N)$. Thus, we must choose $H$ so that $B^{-1/3}=o(H)$ and $H=o(N/q)$, which forces $qB^{-1/3}/N\to0$. Since $B\geq q|\eps|^2$, for $a>0$ we have
\begin{equation}\label{first approx regime}
    |\eps|\geq qN^{-a}\quad\Longrightarrow\quad \frac{qB^{-1/3}}{N}\leq \frac{1}{N}\Bigl(\frac q{|\eps|}\Bigr)^{2/3}\leq N^{2a/3-1}.
\end{equation}

However, if instead $|\eps|$ is sufficiently small, then we may treat the sine factor in \eqref{identity for tmqk} as essentially constant along the progression. Indeed, since sine is $1$-Lipschitz, provided that $qH=o(N)$, we have, uniformly for $m\in[N]$ and $k\in[H]$,
\begin{equation} \label{eq: linear approximation heuristic version}
t_{m+qk}=(m+qk)\bigl(\sin(\omega m)+O(H|\eps|)\bigr)
=t_m+kq\sin(\omega m)+O(NH|\eps|).
\end{equation}
Thus, to obtain a linear approximation with error $O(NH|\eps|)$ tending to $0$, it suffices that $N|\eps|\to 0$, while $H\to\infty$ sufficiently slowly. By \eqref{eq:omega cf parameters}, for $a > 0$ we have
\begin{equation}\label{second approx regime}
    |\eps|<qN^{-a}\quad\Longrightarrow\quad
    N|\eps|\leq N^{7/5-a}.
\end{equation}

The key observation is that both exponents on the right-hand sides of \eqref{first approx regime} and \eqref{second approx regime} are negative for $7/5<a<3/2$, so that we may choose a threshold for $|\eps|$ above which the cubic argument applies and below which the linear argument applies. For concreteness, take $a \coloneq 29/20$. In each of the remaining two lemmas in this subsection, the limits are along $N$ satisfying the corresponding hypothesis in either \eqref{first approx regime} or \eqref{second approx regime}. The first lemma concerns the cubic approximation.

		\begin{lemma}\label{lem:omega cubic}
			Let $p,q,\eps$ be as in \eqref{eq:omega cf parameters}. Suppose that $|\eps|\geq qN^{-29/20}$ and let $H\coloneq\floor{B^{-1/3}W_N}$. Then $H\to\infty$, $qH=o(N)$, and
			\begin{equation}\label{eq:omega cubic error}
				\max_{m\in[N],\,k\in[H]} |t_{m+qk}-P_m(k)|\longrightarrow0.
			\end{equation}
			For $\rho,\eta\in(0,1)$, define the set of \textbf{good base points} by
			\[
			\mathcal G_{N,\omega}(\rho,\eta)\coloneq
			\{m\in[\rho N,N]\cap\Z:|A_m|\geq\eta B\}.
			\]
			Uniformly for $m\in\mathcal G_{N,\omega}(\rho,\eta)$, we have
			\begin{equation}\label{eq:omega cubic size of leading coeff}
				|A_m|\to0,\qquad H^3|A_m|\to\infty,\qquad H^3|A_m|^{4/3}\to0.
			\end{equation}
			Moreover, for some $C_\rho>0$ independent of $\eta$,
			\begin{equation}\label{eq:omega bad bases}
				\limsup_{N\to\infty}\frac{|[N]\smallsetminus\mathcal G_{N,\omega}(\rho,\eta)|}{N}
				\leq \rho+C_\rho\eta.
			\end{equation}
		\end{lemma}

		\begin{proof}
			Since $B\ll N^{-1/5}$, we have $H\asymp B^{-1/3}W_N\to\infty$. Next, the estimate \eqref{first approx regime} gives $qH/N\leq N^{-1/30}W_N=o(1)$. Moreover, the fourth derivative of $k \mapsto (m+qk)\sin(\omega m+\eps k)$ is bounded in absolute value on $[0,H]$ by
			\[
			(N+qH)|\eps|^4+4q|\eps|^3\ll|\eps|B.
			\]
			It follows from Taylor's remainder theorem and the inequality $B\geq N|\eps|^3$ that
			\[
			|t_{m+qk}-P_m(k)|\ll H^4|\eps|B
			\leq |\eps|B^{-1/3}W_N^4\leq N^{-1/3}W_N^4=o(1),
			\]
			which proves \eqref{eq:omega cubic error}. For good base points, $|A_m|\asymp_\eta B$, whence
			\[
			H^3|A_m|\asymp_\eta W_N^3,\qquad
			H^3|A_m|^{4/3}\ll W_N^3 B^{1/3}\ll N^{-11/300}.
			\]
			This proves \eqref{eq:omega cubic size of leading coeff}.

			We turn to \eqref{eq:omega bad bases}. Let $w_N\coloneq q/(q+N|\eps|)$ and $\sigma_N\coloneq\sgn(\eps)$. By \eqref{eq:omega cubic coefficient},
			\[
			-\frac{6A_m}{B}=\sigma_N(1-w_N)\frac mN\cos(\omega m)+3w_N\sin(\omega m).
			\]
			By abusing notation, we pass to a subsequence, still denoted by $(N)$, along which the limsup in \eqref{eq:omega bad bases} is attained, and for which $w_N\to w\in[0,1]$ and $\sigma_N=\sigma$ is constant. The function
			\[
			g(t,\theta)\coloneq \sigma(1-w)t\cos\theta+3w\sin\theta.
			\]
			satisfies $-6A_m/B=g(m/N,\omega m)+o(1)$ uniformly in $m\in[N]$. Hence, for all sufficiently large $N$ in our chosen subsequence, every $m\geq\rho N$ that we exclude satisfies
			\begin{equation} \label{eq:displayed set}
			(m/N,\omega m\bmod 2\pi)\in
			\{(t,\theta)\in[\rho,1]\times(\R/2\pi\Z):|g(t,\theta)|\leq 7\eta\}.
			\end{equation}

			For $t\in[\rho,1]$, the sinusoid $g(t,\cdot)$ has amplitude at least $\max\{(1-w)t,3w\}\geq\rho/2$. Hence the set of $\theta$ with $|g(t,\theta)|\leq7\eta$ has length $O_\rho(\eta)$, uniformly in $t,w,\sigma$. By Fubini's theorem, the set \eqref{eq:displayed set} has normalized product measure $O_\rho(\eta)$ and its boundary has measure zero, since $|g(t,\theta)|=7\eta$ has only finitely many solutions in $\theta$ for each such $t$.

			Finally, the pairs $(m/N,\omega m\bmod 2\pi)$ for $m\in[N]$ are equidistributed in $[0,1]\times(\R/2\pi\Z)$. Indeed, for every interval $(a,b]\subset[0,1]$ and set $I\subset\R/2\pi\Z$, equidistribution of $(\omega m)_m$ gives
			\[
			\frac1N\sum_{aN<m\leq bN}\mathbf1_I(\omega m\bmod 2\pi)
			\longrightarrow (b-a)\frac{|I|}{2\pi}.
			\]
			Thus, the upper limiting proportion of excluded $m\geq\rho N$ is $O_\rho(\eta)$. The remaining $m<\rho N$ contribute at most $\rho$, proving \eqref{eq:omega bad bases}.
		\end{proof}

		Now, for the linear approximation, let $U_q(x)\coloneq q\sin(2\pi x/q)$ for $x\in\R$. We index the residue classes of $m$ by $0\leq h<q$, where ${h\equiv pm \bmod q}$. Since $p$ and $q$ are coprime, each $h$ corresponds to $N/q+O(1)$ elements of $[N]$.

		\begin{lemma}\label{lem:omega linear}
			Let $p,q,\eps$ be as in \eqref{eq:omega cf parameters}. If $|\eps|<qN^{-29/20}$ and $H\coloneq\floor{W_N}$, then $H\to\infty$ and $qH=o(N)$. Moreover, uniformly for $m\in[N]$, $k\in[H]$, and ${h\equiv pm\bmod q}$,
			\begin{equation}\label{eq:omega linear approximation}
				t_{m+qk}=t_m+kU_q(h)+O(N^{-1/25}).
			\end{equation}
		\end{lemma}

        \begin{proof}
    Clearly, $H\to\infty$ and $qH\leq N^{41/100}=o(N)$, while
    \eqref{second approx regime} gives $NH|\eps|\leq N^{-1/25}$.
    Since $\omega m-2\pi pm/q=m\eps/q$ and sine is $1$-Lipschitz, we have
    \[
    q\sin(\omega m)=U_q(h)+O(N|\eps|).
    \]
    Substituting this into \eqref{eq: linear approximation heuristic version} gives \eqref{eq:omega linear approximation}.
        \end{proof}

		\subsection{A seminorm estimate for linear iterates}
To prove Proposition~\ref{prop:omega characteristic} in the linear regime, we will apply Lemma~\ref{lem:omega linear}, which gives us $t_{m+qk}=t_m+kU_q(h)+o(1)$ with all the required restrictions on the variables. This formula suggests that it will be useful to group the base points $m$ according to their residue class $h$, since within each fixed residue class, $U_q(h)$ is fixed. However, $t_m$ may still vary among $m$ with the same $h$. The following lemma makes this ultimately tractable, with the correct choices of $b$ and $w_k$ in \eqref{eq:omega slopes norm vanishing}. We will apply it with $Q=q$ and $u_{q,h}=U_q(h)$.

The proof may be regarded as an adaptation of the argument of Frantzikinakis and Wierdl in \cite[Lemma 4.2]{frawierdl09}.
		\begin{lemma}\label{lem:omega slopes}
			Let $r\in\N$. There exists $s=s(r)\geq2$ with the following property. Let $(X,\mathcal B,\mu,T)$ be an invertible probability-preserving system, let $k_1,\dotsc,k_r$ be distinct nonzero integers, and let $f_1,\dotsc,f_r\in L^\infty(\mu)$. For each $Q\in\N$, let $(u_{Q,t})_{t\in I_Q}$ be a family of real numbers such that, for some fixed $C\geq1$,
			\begin{equation} \label{lem:omega slopes hypotheses}
			|u_{Q,t}|\leq CQ, \qquad
			\sup_{\ell\in\Z}|\{t\in I_Q:\floor{u_{Q,t}}=\ell\}|\leq C.
			\end{equation}
			If $\seminorm{f_{j_0}}_s=0$ for some $j_0\in \{1,\dotsc, r\}$, then the joint limit
			\begin{equation}\label{eq:omega slopes norm vanishing}
				\lim_{(H,Q)\to\infty}\frac1Q\sum_{t\in I_Q}
				\sup_{\substack{b\in\R\\ |w_k|\leq1}}
				\Bigl\|\E_{k\in[H]} w_k
				\prod_{j=1}^r T^{k_j\floor{u_{Q,t}k+b}}f_j\Bigr\|_2=0.
			\end{equation}
		\end{lemma}
		\begin{proof}
			Relabeling if necessary, assume that $j_0=r$ and  $\norm{f_j}_\infty \leq 1$ for all $j\in \{1,\dotsc, r\}$. Take $s\coloneq\max_{1\leq j\leq 2^r}s(1,j)$, where $s(1,j)$ is given by Lemma~\ref{lem:upgraded T:DKS}. For $u\in\R$, let
			\[
			A_H(u)\coloneq\sup_{\substack{b\in\R\\ |w_k|\leq1}}
			\Bigl\|\E_{k\in[H]}w_k\prod_{j=1}^r T^{k_j\floor{uk+b}}f_j\Bigr\|_2.
			\]
			We first apply the van der Corput trick $r$ times, retaining $f_r$ at each step. The resulting bound will depend on $u$ only through $\floor{uh}$ with $h\in[K]$, where $K$ is fixed before taking the limit in \eqref{eq:omega slopes norm vanishing}.

			As in the proof of Lemma~\ref{lem: basic properties of seminorms}, write $\Delta_a g\coloneq\overline g\cdot T^a g$ for $a\in\Z$. Write $k_0\coloneq0$ and $d_i\coloneq k_r-k_{i-1}$ for $i\in \{1,\dotsc,r\}$. We claim that, for every $K\in[H]$,
			\begin{equation}\label{eq:omega differencing}
				A_H(u)^{2^r}
				\ll_r \frac1K+\frac KH +\E_{h_1,\dotsc,h_r\in[K]}\!
				\sum_{c_1,\dotsc,c_r\in\{0,1\}}
				\left|\int_X\Delta_{d_r n_r}\cdots\Delta_{d_1 n_1}f_r\,{\rm d}\mu\right|,
			\end{equation}
			where $n_i\coloneq\floor{uh_i}+c_i$.

			For concreteness, we prove \eqref{eq:omega differencing} for $r=2$, so $d_1=k_2$ and $d_2=k_2-k_1$. Fix $b\in\R$ and the weights $|w_k|\leq1$, extending them by zero outside $[H]$. Let
			\[
			v_k\coloneq\floor{uk+b},\qquad
			F_k\coloneq w_k\,T^{k_1v_k}f_1\cdot T^{k_2v_k}f_2.
			\]
			By Lemma~\ref{lem: vdC},
			\[
			\Bigl\|\E_{k\in[H]}F_k\Bigr\|_2^2
			\ll \frac1K+\frac KH+
			\E_{h_1\in[K]}\left|\E_{k\in[H]}\int_X F_{k+h_1}\overline{F_k}\,{\rm d}\mu\right|.
			\]
			For each $h_1\in[K]$, we have
			\[
			v_{k+h_1}-v_k=\floor{uh_1}+c_1=n_1,\qquad c_1\in\{0,1\}.
			\]
            We split the correlation average
            \[
            \E_{k\in[H]}\int_X F_{k+h_1}\overline{F_k}\,{\rm d}\mu
            \]
            according to the value of $c_1$. For fixed $h_1,c_1$, let
			\[
			G_j\coloneq\Delta_{k_jn_1}f_j\quad(j=1,2),\qquad
			\widetilde w_k\coloneq w_{k+h_1}\overline{w_k}\,
			\mathbf1_{\{v_{k+h_1}-v_k=n_1\}}.
			\]
			The contribution to the correlation average from the $k \in [H]$ for which $v_{k+h_1}-v_k=n_1$ is
			\[
			\E_{k\in[H]}\widetilde w_k
			\int_X T^{k_1v_k}G_1\cdot T^{k_2v_k}G_2\,{\rm d}\mu =\int_X G_1\cdot\E_{k\in[H]}\widetilde w_k T^{d_2v_k}G_2\,{\rm d}\mu,
			\]
			where we used measure preservacy of $\mu$. Thus, by Cauchy--Schwarz and $\norm{G_1}_2\leq1$, this contribution's absolute value is at most
			\[
			B_{h_1,c_1}\coloneq\Bigl\|\E_{k\in[H]}\widetilde w_k T^{d_2v_k}G_2\Bigr\|_2.
			\]
			Thus the absolute value of the correlation average is at most $B_{h_1,0}+B_{h_1,1}$. Squaring the bound given by Lemma~\ref{lem: vdC} and applying Cauchy--Schwarz in $h_1,c_1$, we obtain
			\begin{equation}\label{eq:bound for fourth power}
			\Bigl\|\E_{k\in[H]}F_k\Bigr\|_2^4
			\ll\frac1K+\frac KH+\E_{h_1\in[K]}\sum_{c_1\in\{0,1\}}B_{h_1,c_1}^2,
			\end{equation}
			since $(1/K+K/H)^2\ll1/K+K/H$.

			We now apply Lemma~\ref{lem: vdC} to the sequence $(\widetilde w_k T^{d_2v_k}G_2)_{k\in\N}$. For $h_2\in[K]$, split the resulting correlation average
            \[
\E_{k\in[H]}
\widetilde w_{k+h_2}\overline{\widetilde w_k}
\int_X T^{d_2v_{k+h_2}}G_2\cdot
T^{d_2v_k}\overline{G_2}\,{\rm d}\mu.
            \]
            according to $v_{k+h_2}-v_k=\floor{uh_2}+c_2=n_2$, where $c_2\in\{0,1\}$. On each class, invariance  gives
			\[
			\int_X T^{d_2v_{k+h_2}}G_2\cdot T^{d_2v_k}\overline{G_2}\,{\rm d}\mu
			=\int_X\Delta_{d_2n_2}G_2\,{\rm d}\mu =\int_X\Delta_{d_2n_2}\Delta_{d_1n_1}f_2\,{\rm d}\mu.
			\]
			This integral is independent of $k$ on the class. Since $|\widetilde w_{k+h_2}\overline{\widetilde w_k}|\leq1$, it follows that
			\[
			B_{h_1,c_1}^2\ll \frac1K+\frac KH+
			\E_{h_2\in[K]}\sum_{c_2\in\{0,1\}}
			\left|\int_X\Delta_{d_2n_2}\Delta_{d_1n_1}f_2\,{\rm d}\mu\right|.
			\]
			Substituting this into \eqref{eq:bound for fourth power} and taking the supremum over $b$ and the weights proves \eqref{eq:omega differencing} for $r=2$. In particular, only $f_2$ and its conjugate occur in the resulting integral, since
			\[
			\Delta_{d_2n_2}\Delta_{d_1n_1}f_2
			=f_2\cdot T^{d_1n_1}\overline{f_2}\cdot T^{d_2n_2}\overline{f_2}
			\cdot T^{d_1n_1+d_2n_2}f_2.
			\]

			For $r=1$, the last van der Corput estimate alone suffices, with $G_2$ replaced by $f_1$ and $d_2$ by $k_1$. For $r>2$, the first application leaves the functions $\Delta_{k_jn_1}f_j$ with coefficients $k_j-k_1$, $2\leq j\leq r$. These coefficients are again distinct and nonzero. We leave the induction on $r$ to the reader.

			We next average \eqref{eq:omega differencing} over the slopes. Fix $K$, the $h_i$, and the $c_i$. We observe that
            \begin{equation} \label{eq:expanding the iterated difference}
\Delta_{d_r n_r}\cdots\Delta_{d_1 n_1}f_r = \prod_{\delta\in\{0,1\}^r} T^{\sum_{i=1}^r\delta_i d_i n_i} \mathcal C^{r-|\delta|}f_r,
\end{equation}
where $\mathcal C$ denotes complex conjugation and $|\delta|=\sum_i\delta_i$. Writing $v \coloneq u - \floor u$ and
			\[
            L_\delta\coloneq\sum_{i=1}^r\delta_i d_i h_i,\qquad
			z_\delta\coloneq\sum_{i=1}^r\delta_i d_i(\floor{vh_i}+c_i),
			\]
we have the identity on the time iterates appearing in \eqref{eq:expanding the iterated difference}
            \[
            \sum_{i=1}^r\delta_i d_i n_i=\floor u L_\delta+z_\delta.
            \]
			Since $0\leq\floor{vh_i}<h_i\leq K$, the set $\{ z_\delta \}$ is finite. For each possible value of $z_\delta$, we group the factors in \eqref{eq:expanding the iterated difference} with equal $L_\delta$, writing $\mathcal L \coloneq \{L_\delta \}$ and $F_L$ for the product of the corresponding functions translated by $z_\delta$. The minimum $L_* \coloneq \min \mathcal L$ is attained for exactly one $\delta$, since $d_i h_i\neq0$ and the minimizing choice is $\delta_i=1$ precisely when $d_i<0$. Thus $F_{L_*}$ is a translate of $f_r$ or $\overline{f_r}$, so $\seminorm{F_{L_*}}_s=0$ by Lemma~\ref{lem: basic properties of seminorms}.

            By the second bound in \eqref{lem:omega slopes hypotheses}, averaging the absolute value of the integral in \eqref{eq:omega differencing} over $t\in I_Q$ with normalization $1/Q$ gives an upper bound consisting of finitely many terms of the form
\begin{equation} \label{eqn: intermediate eqn 1}
    \frac C Q\sum_{|\floor u|\leq CQ+1}
    \left|\int_X\prod_{L\in\mathcal L} T^{\floor u L}F_L\,{\rm d}\mu\right|.
\end{equation}
Applying $T^{\floor u(1-L_*)}$ inside the integral in \eqref{eqn: intermediate eqn 1} replaces the values $L$ in the time iterates by the distinct positive integers $L+1-L_*$. For $\floor u>0$, write $n\coloneq\floor u$ and $M\coloneq\floor{CQ+1}$. Choose weights $w_n$ of modulus one so that each weighted integral equals its absolute value. By Cauchy--Schwarz,
\begin{multline*}
    \E_{n\in[M]}
    \left|\int_X\prod_{L\in\mathcal L}
    T^{n(L+1-L_*)}F_L\,{\rm d}\mu\right| =
    \int_X\E_{n\in[M]}w_n
    \prod_{L\in\mathcal L}T^{n(L+1-L_*)}F_L\,{\rm d}\mu \\ \leq
    \Bigl\|\E_{n\in[M]}w_n
    \prod_{L\in\mathcal L}T^{n(L+1-L_*)}F_L\Bigr\|_2.
\end{multline*}
This tends to zero by Lemma~\ref{lem:upgraded T:DKS} with $d=1$ and $R=0$, since $|\mathcal L|\leq2^r$ and \eqref{eq:seminorm-product} gives $\seminorm{F_{L_*}}_{s(1,|\mathcal L|)}=0$. Since $CM/Q=O(1)$, the contribution from $\floor u>0$ to \eqref{eqn: intermediate eqn 1} tends to zero. For $\floor u<0$, a similar argument applies. The term with $\floor u=0$ is $O(1/Q)$.

			For fixed $K$ there are only finitely many choices of the $h_i$ and $c_i$. Averaging \eqref{eq:omega differencing} and using $|I_Q| \ll_C Q$, which follows from \eqref{lem:omega slopes hypotheses}, and H\"older's inequality, we obtain
			\[
			\limsup_{(H,Q)\to\infty}\frac1Q\sum_{t\in I_Q} A_H(u_{Q,t})
			\ll_{C,r} K^{-1/2^r}.
			\]
			Letting $K\to\infty$ proves \eqref{eq:omega slopes norm vanishing}.
		\end{proof}

		\subsection{Equidistribution in the linear regime}
		To control the exceptional slopes arising from our use of the Green--Tao theorem (Theorem~\ref{T:GT}), we will need that the $U_q(h)$ from Lemma~\ref{lem:omega linear} are equidistributed.

		\begin{lemma}\label{lem:omega equidistribution fact}
			For every $\beta\in\R\setminus\{0\}$ and every interval $I\subset\T$,
			\[
			\lim_{q\to\infty}\frac1q
			\bigl|\{h+1\in[q] : \beta U_q(h)\bmod1\in I\}\bigr|=m_{\T}(I),
			\]
			where $m_{\T}$ is normalized Lebesgue measure on $\T$.
		\end{lemma}

		\begin{proof}
			By Weyl's criterion, it suffices to show that, for every nonzero $\gamma\in\R$,
			\[
			\lim_{q \to \infty} \E_{h + 1 \in [q]}\exp(2\pi i\gamma U_q(h)) = 0.
			\]
			We argue as in Proposition~\ref{prop: bracketless equi thm}. Let $J\coloneq\floor{q^{3/5}}$. Since $U_q(\cdot)$ is $q$-periodic,
			\[
			\E_{h + 1 \in [q]}\exp(2\pi i\gamma U_q(h))
			=\E_{h + 1 \in [q]}\E_{k\in[J]}\exp(2\pi i\gamma U_q(h+k)).
			\]
			Let $P_{q,h}$ be the Taylor polynomial of order two of $\gamma U_q(h+k)$ at $k=0$. The coefficient of $k^2$ is
			\[
			A_q(h)\coloneq -2\pi^2\gamma q^{-1}\sin(2\pi h/q).
			\]
			Since $\norm{U_q'''}_\infty\ll q^{-2}$, Taylor's remainder theorem implies
			\[
			\max_{\substack{h+1\in [q] \\k\in[J]}}
			|\gamma U_q(h+k)-P_{q,h}(k)|\ll_\gamma J^3/q^2=o(1).
			\]
			Fix $\eta\in(0,1)$. For $h$ with $|\sin(2\pi h/q)|\geq\eta$, we have $|A_q(h)|\asymp_{\gamma,\eta} q^{-1}$, so $|A_q(h)|\to0$ and $J^2|A_q(h)|\to\infty$ uniformly in these $h$ as $q \to \infty$. Applying Lemma~\ref{lem:polynomial-flow} with $d=2$ to the flow $b^t x \coloneq x+t\bmod1$ on $\T$, the point $0$, and the function $x\mapsto\exp(2\pi i x)$, we obtain
			\[
			\E_{k\in[J]}\exp(2\pi i\gamma U_q(h+k))
			=\E_{k\in[J]}\exp(2\pi i P_{q,h}(k))+o(1)=o(1)
			\]
			uniformly in the same $h$. The remaining $h$ lie in a bounded number of intervals of total length $2q\arcsin(\eta)/\pi\ll\eta q$. It follows that
			\[
			\limsup_{q\to\infty}
			\left|
			\mathbb E_{h+1\in[q]}
			\exp(2\pi i\gamma U_q(h))
			\right|
			\ll\eta,
			\]
			so letting $\eta\to0$ completes the proof.
		\end{proof}
		
		In our proof of Proposition~\ref{prop: omega bracketless equi thm}, the next proposition will play the same role in the linear regime as Lemma~\ref{lem:polynomial-flow} does in the cubic regime. Since the sequence $(b^{kU_q(h)}x)_{k\in\N}$ need not be equidistributed in $X$ for every $h$ (as, for example, when $h = 0$), we average over $h$.

		\begin{proposition}\label{prop:omega linear flow}
			Let $X=G/\Gamma$ be a nilmanifold with $G$ connected and simply connected, and suppose that the flow $b^t$ has a dense orbit in $X$. If $F\in C(X)$ and $\int_X F\,{\rm d}m_X=0$, then
			\begin{equation*}
				\lim_{(H,q)\to\infty} \E_{h+1\in[q]}
				\sup_{x\in X}
				\left|\E_{k\in[H]} F(b^{kU_q(h)}x)\right|=0.
			\end{equation*}
		\end{proposition}

		\begin{proof}
			As in Lemma~\ref{lem:polynomial-flow}, assume that $\norm{F}_{\text{Lip}(X)}\leq 1$ without loss of generality. Let
			\[
			D_H(u)\coloneq\sup_{x\in X}\left|\E_{k\in[H]}F(b^{ku}x)\right|.
			\]
			Fix $\delta>0$ sufficiently small. We claim that there exist $M_\delta>0$ and a finite set $B_\delta\subset\R\setminus\{0\}$, depending only on $\delta$, such that, for all $H \in \N$ and $u\in \R$,
			\[
			D_H(u)>\delta\quad\Longrightarrow\quad
			H\norm{u\beta}_{\T}\leq M_\delta\quad\text{for some }\beta\in B_\delta.
			\]
			Indeed, if $D_H(u)>\delta$, then let $x=g\Gamma$ be such that
			\[
			\left|\E_{k\in[H]}F(b^{ku}x)\right|>\delta.
			\]
			Apply Theorem~\ref{T:GT} to $k\mapsto b^{ku}g$ to get a nontrivial horizontal character $\chi$ with
			\[
			\norm{\chi}\leq M_\delta,\qquad
			\norm{\chi(b^{ku}g)}_{C^\infty[H]}\leq M_\delta.
			\]
			Now, there are only finitely many nontrivial horizontal characters with $\norm{\chi}\leq M_\delta$. Each of them satisfies $\chi(b^t)=\exp(2\pi i\beta t)$ for some $\beta\in\R$, and $\beta \neq 0$ since the flow has a dense orbit by hypothesis. Let $B_\delta$ consist of all such $\beta$. Since $\chi(b^{ku}g)=\exp(2\pi i ku\beta)\chi(g)$,
			\[
				\norm{\chi(b^{ku}g)}_{C^\infty[H]} = H\norm{u\beta}_{\T}
			\]
			by \eqref{eq: norms on horizontal characters}. This proves the claim.

			Fix $\tau\in(0,1/2)$. For $H\geq M_\delta/\tau$, the claim gives
			\[
			\E_{h+1\in[q]} D_H(U_q(h))
			\leq \delta+\sum_{\beta\in B_\delta}\frac1q
			\bigl|\{h +1 \in [q] : \norm{\beta U_q(h)}_{\T}\leq\tau\}\bigr|,
			\]
			since $D_H(u)\leq1$. By Lemma~\ref{lem:omega equidistribution fact}, it follows that
			\[
			\limsup_{(H,q)\to\infty} \E_{h+1\in[q]} D_H(U_q(h)) \leq \delta+2\tau|B_\delta|,
			\]
			so let $\tau \to 0$ and then $\delta \to 0$ to finish the proof.
		\end{proof}

        \subsection{Completion of the proofs}

\begin{proof}[Proof of Proposition~\ref{prop: omega bracketless equi thm}]
As in the proof of Proposition~\ref{prop: bracketless equi thm}, we may assume that $b^t$ has a dense orbit in $X$ by passing to the orbit closure. Let $F\in C(X)$ satisfy $\int_X F\,{\rm d}m_X=0$, and let $v_n\coloneq F(b^{t_n}x)$.

For each $N$, take $p,q,\eps$ as in \eqref{eq:omega cf parameters} and $H$ as in Lemma~\ref{lem:omega cubic} or Lemma~\ref{lem:omega linear}, according to the size of $|\eps|$. In either case, $H\to\infty$ and $qH=o(N)$. Let
\[
D_{N,m}(v)\coloneq\E_{k\in[H]}v_{m+qk}.
\]
By Lemma~\ref{lem:double averaging trick}, it suffices to show that
\begin{equation}\label{eq:omega double averaging vanishes}
    \lim_{N\to\infty}\E_{m\in[N]} |D_{N,m}(v)|=0.
\end{equation}

\medskip
\noindent\emph{The cubic regime.}
Suppose $|\eps|\geq qN^{-29/20}$. Let $\rho\in(0,1)$, and let $\eta>0$ be small enough that $\rho+C_\rho\eta<1$ in \eqref{eq:omega bad bases}. The first two estimates in \eqref{eq:omega cubic size of leading coeff} verify the hypotheses of Lemma~\ref{lem:polynomial-flow} for the family of polynomials $P_m$ with $m\in\mathcal G_{N,\omega}(\rho,\eta)$. Therefore, uniformly in these $m$,
\[
D_{N,m}(v) = \E_{k\in[H]}F(b^{P_m(k)}x)+o(1)=o(1),
\]
where the first equality follows from \eqref{eq:omega cubic error} and continuity of the flow action on $X$ (cf. the proof of Proposition~\ref{prop: bracketless equi thm}). By \eqref{eq:omega bad bases}, we obtain
\[
\limsup_{\substack{N\to\infty\\|\eps|\geq qN^{-29/20}}}
\E_{m\in[N]}|D_{N,m}(v)|
\leq (\rho+C_\rho\eta)\norm{F}_\infty.
\]
Letting $\eta\to0$ and then $\rho\to0$ proves \eqref{eq:omega double averaging vanishes} in the cubic regime.

\medskip
\noindent\emph{The linear regime.}
Now, suppose instead that $|\eps|<qN^{-29/20}$. As in Lemma~\ref{lem:omega linear}, we group the base points $m$ according to $h\equiv pm\bmod q$ for the residue class $h+1 \in [q]$. By \eqref{eq:omega linear approximation} and continuity of the flow action,
\[
D_{N,m}(v)=\E_{k\in[H]}F(b^{kU_q(h)}b^{t_m}x)+o(1)
\]
uniformly in $m$. Since each $h$ corresponds to $N/q+O(1)$ base points, taking the supremum over the starting point in each residue class gives
\[
\E_{m\in[N]}|D_{N,m}(v)|
\leq \E_{h+1\in[q]}\sup_{y\in X}
\left|\E_{k\in[H]}F(b^{kU_q(h)}y)\right|+O_F(q/N)+o(1).
\]
The right-hand side tends to zero by Proposition~\ref{prop:omega linear flow}.
\end{proof}

\begin{proof}[Proof of Proposition~\ref{prop:omega characteristic}]
Let $s$ be the maximum of the $s$ values given by Lemma~\ref{lem:upgraded T:DKS} with $d=3$ and Lemma~\ref{lem:omega slopes}. Assume that $\seminorm{f_{j_0}}_s=0$ for some $j_0\in\{1,\dotsc,r\}$. By \eqref{eq:seminorm-product}, $\seminorm{f_{j_0}}_{s'}=0$ for every $s' \in [s]$. Without loss of generality, assume $\norm{f_j}_\infty\leq1$ for all $j\in\{1,\dotsc,r\}$.

For each $N$, choose $p,q,\eps$ as in \eqref{eq:omega cf parameters} and let $H$ be given by Lemma~\ref{lem:omega cubic} or Lemma~\ref{lem:omega linear}, according to the size of $|\eps|$. Again $H\to\infty$ and $qH=o(N)$. Set
\[
v_n\coloneq\prod_{j=1}^r T^{k_j\floor{t_n}}f_j,
\qquad
D_{N,m}(v)\coloneq\E_{k\in[H]}v_{m+qk}.
\]
By Lemma~\ref{lem:double averaging trick}, it suffices to show that
\begin{equation}\label{eq:omega double averaging norm vanishes}
\lim_{N\to\infty}\E_{m\in[N]}\norm{D_{N,m}(v)}_2=0.
\end{equation}

\medskip
\noindent\emph{The cubic regime.}
Suppose $|\eps|\geq qN^{-29/20}$. Let $\rho\in(0,1)$ and let $\eta>0$ be so that $\rho+C_\rho\eta<1$ in \eqref{eq:omega bad bases}. For $m\in\mathcal G_{N,\omega}(\rho,\eta)$, let $b_m\coloneq\floor{|A_m|^{-1/3}}$ and $V_m\coloneq\floor{H/b_m}$ be as in the proof of Proposition~\ref{prop:characteristic}. Since $|A_m|\asymp_\eta B$, we have
\[
b_m\asymp_\eta B^{-1/3},\qquad V_m\asymp_\eta W_N\to\infty,
\qquad b_m/H\ll_\eta W_N^{-1}=o(1).
\]
On the progressions $k=b_m\ell+t$, with $t\in[b_m]$ and $\ell + 1 \in [V_m]$, the same calculation as in \eqref{eq:normalization-error} gives
\[
\bigl|(A_m b_m^3-\sgn(A_m))\ell^3\bigr|
\ll H^3|A_m|^{4/3}=o(1)
\]
by the last estimate in \eqref{eq:omega cubic size of leading coeff}. Together with \eqref{eq:omega cubic error}, this proves the claim in the proof of Proposition~\ref{prop:characteristic} with $t_{m+qk}$ in place of $(m+qk)\sin(m+qk)$. Arguing similarly to the derivation of \eqref{eq:norm vanishing on a good block},
we apply Lemma~\ref{lem:upgraded T:DKS} with $d=3$ to obtain
\[
\sup_{\substack{m\in\mathcal G_{N,\omega}(\rho,\eta)\\t\in[b_m]}}
\Bigl\|
\E_{\ell+1\in[V_m]}
\prod_{j=1}^r
T^{k_j\floor{t_{m+q(b_m\ell+t)}}}f_j
\Bigr\|_2=o(1).
\]
Since these progressions partition $[b_mV_m]$ and
$0\leq H-b_mV_m<b_m$, the terms with $k$ such that $b_mV_m<k\leq H$
contribute at most $b_m/H=o(1)$ in $L^2(\mu)$.
Thus $\norm{D_{N,m}(v)}_2=o(1)$ uniformly in these $m$.

Since $\norm{D_{N,m}(v)}_2\leq1$ for every $m$,
it follows from \eqref{eq:omega bad bases} that
\[
\limsup_{\substack{N\to\infty\\|\eps|\geq qN^{-29/20}}}
\E_{m\in[N]}\norm{D_{N,m}(v)}_2
\leq \rho+C_\rho\eta.
\]
Letting $\eta\to0$ and then $\rho\to0$ proves \eqref{eq:omega double averaging norm vanishes} in the cubic regime.

\medskip
\noindent\emph{The linear regime.}
Now, suppose instead that $|\eps|<qN^{-29/20}$. Group the base points $m$ according to the residue class $h\equiv pm\bmod q$ with $h+1\in [q]$. Again, each $h$ corresponds to $N/q+O(1)$ base points. Now let $\eta\in(0,1)$ and 
\[
I_q\coloneq\{h + 1 \in [q] : |\cos(2\pi h/q)|\geq\eta\}.
\]
We will work only with $h \in I_q$. The indices outside $I_q$ lie in two intervals of total length $2q\arcsin(\eta)/\pi\ll\eta q$, so there are $O(\eta q+1)$ such indices. Hence the discarded residue classes account for a proportion $O(\eta)+o(1)$ of the base points.

Every interval of length one contains at most $C_\eta$ of the values $U_q(h)$ with $h\in I_q$, counted with multiplicity. To see this, note that on each component of $\{x\in[0,q):|\cos(2\pi x/q)|\geq\eta\}$, we have $|U_q'(x)|\geq2\pi\eta$, hence the preimage of an interval of length one in each component has length at most $1/(2\pi\eta)$ and contains at most $1+1/(2\pi\eta)$ integers. The number of components is bounded by a constant that does not depend on $q$ or $\eta$. Since $|U_q(h)|\leq q$, the values $(U_q(h))_{h\in I_q}$ satisfy the hypotheses of Lemma~\ref{lem:omega slopes} with $C=C_\eta$.

By \eqref{eq:omega linear approximation}, for all sufficiently large $N$,
\[
\floor{t_{m+qk}}=\floor{t_m+kU_q(h)+\tfrac12}+c_{m,k},
\qquad c_{m,k}\in\{-1,0\}.
\]
For each $c\in\{-1,0\}$, let $A_{H,c}(u)$ denote $A_H(u)$ from the proof of Lemma~\ref{lem:omega slopes} with each $f_j$ replaced by $T^{k_jc}f_j$. Splitting the average defining $D_{N,m}(v)$ according to $c_{m,k}$ gives
\begin{align*}
	D_{N,m}(v)
	&=\E_{k\in[H]}\prod_{j=1}^r T^{k_j\floor{t_{m+qk}}}f_j\\
	&=\sum_{c\in\{-1,0\}}\E_{k\in[H]}
	\mathbf1_{\{c_{m,k}=c\}}
	\prod_{j=1}^r T^{k_j\floor{t_m+kU_q(h)+\tfrac12}}(T^{k_jc}f_j).
\end{align*}
Taking $b=t_m+1/2$ and $w_k=\mathbf1_{\{c_{m,k}=c\}}$
in the definition of $A_{H,c}(U_q(h))$, we obtain
\[
\norm{D_{N,m}(v)}_2
\leq\sum_{c\in\{-1,0\}}A_{H,c}(U_q(h))
\]
by the
triangle inequality. Therefore,
\[
\E_{m\in[N]}\norm{D_{N,m}(v)}_2
\leq\sum_{c\in\{-1,0\}}\frac1q\sum_{h\in I_q}A_{H,c}(U_q(h))
+O(q/N)+O(\eta)+o(1).
\]
By Lemma~\ref{lem: basic properties of seminorms}, $\seminorm{T^{k_{j_0}c}f_{j_0}}_s=0$ for both choices of $c$. Thus \eqref{eq:omega slopes norm vanishing} applies to each of the two sums as $H$ and $q$ jointly tend to infinity. Letting $\eta \to 0$ proves \eqref{eq:omega double averaging norm vanishes} in the linear regime as well.
\end{proof}

\begin{reptheorem}{thm:omega}
    Let $\omega\in\R$ satisfy $\omega/\pi\notin\Q$. Then the conclusions of Theorems~\ref{thm:convergence} and~\ref{thm:equidistribution} hold with $\floor{n\sin n}$ replaced by $\floor{n\sin(\omega n)}$.
\end{reptheorem}
\begin{proof}
    Proposition~\ref{prop: omega bracketless equi thm} shows the hypothesis of Lemma~\ref{lem: bracket reduction nilf} holds for the sequence $(t_n)_{n\in\N}$. The lemma then gives the equidistribution statement of Theorem~\ref{thm:equidistribution} for $\floor{t_n}$.

    As in the proof of Corollary~\ref{cor:nilaverages}, applying the equidistribution assertion on $X^r$ gives the comparison of the two averages on nilsystems and hence, by approximation, on inverse limits of nilsystems. By Proposition~\ref{prop:omega characteristic} and Lemma~\ref{lem:upgraded T:DKS} with $d=1$ and $R=0$, a common finite-step nilfactor is characteristic for both averages. The conclusion now follows by the same ergodic decomposition argument as in the proof of Theorem~\ref{thm:convergence}.
\end{proof}
		
	\end{document}